\documentclass[11pt,a4paper]{article}
\usepackage[margin=2.55cm]{geometry}
\usepackage[T1]{fontenc}
\usepackage[utf8]{inputenc}
\usepackage{xcolor}
\usepackage{graphicx}
\usepackage{comment}
\usepackage{algorithm}
\usepackage{algpseudocode}
\usepackage{enumitem}
\usepackage{amsmath,amssymb,amsthm,mathtools,booktabs,hyperref}
\hypersetup{hidelinks}
\newtheorem{theorem}{Theorem}[section]
\newtheorem{lemma}[theorem]{Lemma}

\newtheorem{corollary}[theorem]{Corollary}
\theoremstyle{definition}\newtheorem{definition}[theorem]{Definition}
\theoremstyle{remark}\newtheorem{remark}[theorem]{Remark}
\newcommand{\F}{\mathbb F_2}
\newcommand{\supp}{\operatorname{supp}}
\newcommand{\aff}{\operatorname{aff}}
\newcommand{\sgn}{\operatorname{sgn}}
\newcommand{\E}{\mathbb E}
\title{Minimum-Density Sign Representations of Boolean Functions\\
Beyond the Fourier Support\\
{\large An Infinite Family of Monotone Counterexamples}}
\author{
Erhan Oztop$^{1,2}$\\[6pt]
\small $^{1}$ SISReC, OTRI, The University of Osaka, Japan\\
\small $^{2}$ Ozyegin University, Istanbul, Turkey\\[2pt]
\scriptsize \texttt{erhan.oztop@\{otri.osaka-u.ac.jp, ozyegin.edu.tr\}}
}
\date{20 December 2026}
\begin{document}
\maketitle
\begin{abstract}
A real multilinear polynomial $p$ strictly sign-represents a bipolar Boolean function $f$ taking values in $\{-1,+1\}$ if $fp>0$ at every vertex of the Boolean cube. The density of such a representation is the number of its nonzero monomial coefficients. In 1993, Saks asked whether the minimum density of a sign representation can always be attained using only monomials in the Fourier support of the function, i.e., those with nonzero Fourier coefficients. We answer this question negatively under the strict sign representation convention. For every $n\geq 7$, we construct an explicit monotone Boolean function of $n$ variables whose minimum density is $n+2$, whereas its minimum density restricted to the Fourier support is $n+3$. Both minimum densities are established analytically. Furthermore, for these functions, intersecting the monomial support of any minimum-density representation with the Fourier support leaves a set of monomials on which no strict sign representation exists.
\end{abstract}

\section{Introduction}

A multilinear polynomial $p$ strictly sign-represents
$f:\{-1,1\}^n\to\{-1,1\}$ if $f(\mathbf{x})p(\mathbf{x})>0$ at every
cube vertex $\mathbf{x}$. Its density is the number of nonzero monomial coefficients.
The Fourier expansion of $f$ is itself a strict sign representation.
Saks asked whether a sign representation of minimum density can always
be chosen with monomial support contained in the Fourier support of
$f$ \cite[p.~227, Question~2.21]{Saks}. His sign convention assigns
$+1$ at zero \cite[p.~216, Section~2.2]{Saks}.

Fourier analysis has long been used to study the density of polynomial
threshold representations. Bruck characterized sign representability
on a prescribed monomial support~\cite{Bruck1990}.
The construction of Bruck and Smolensky gives density bounds using
only monomials in the Fourier support of the function
\cite{BruckSmolensky,Saks}.
Gotsman and Linial~\cite{GotsmanLinial1994} established fundamental
relationships between the spectral properties of Boolean functions
and their threshold representations.
For unrestricted sign representations, Oztop~\cite{Oztop2006}
established the universal upper bound of $\frac{3}{4}2^n$
on the minimum density for $n\geq 2$, which, to our knowledge,
remains the best known universal ratio bound.
Other work has investigated extremal properties of polynomial
threshold functions, developed algorithms for finding sparse
representations, determined exact densities in low dimensions,
and established combined density and weight bounds
\cite{ODonnellServedio,Oztop2009,SezenerOztop2015,OztopAsada2022}.
The Fourier support is thus a natural place to seek sparse
representations. Saks' question asks whether it always contains
the support of a minimum-density representation.

For every $n\geq 7$, we construct an explicit monotone Boolean function
with minimum density $n+2$ and Fourier-restricted minimum density
$n+3$. Our construction starts with a seven-variable counterexample,
for which both minimum densities are established analytically.
We then extend this example to arbitrary dimensions $n>7$,
preserving the density gap.

Under the strict sign representation convention discussed by
Saks~\cite[p.~217]{Saks}, this density gap provides a negative
answer to Question~2.21, as well as to both parts of Question~2.22
\cite[p.~227]{Saks}. Indeed, for any minimum-density representation
of our examples with monomial support $S$, there exists no sign
representation supported in $S\cap T$, where $T$ is the Fourier
support of the function. In particular, the spectral projection
of such a representation onto $T$ fails to sign-represent
the function.
\section{Preliminaries}
For $n\geq 1$, we work on the bipolar Boolean cube $\{-1,+1\}^n$.  Throughout the paper, unless otherwise stated, $h$ denotes
a bipolar Boolean function
$h:\{-1,+1\}^n\to\{-1,+1\}$. Bipolar and real vectors are bold, while binary
vectors and masks are non-bold. Functions and scalar coordinate
entries are non-bold. The binary encoding $u\in\F^n$ of a bipolar
vertex $\mathbf{x}$ is given by $x_i=(-1)^{u_i}$. We use
$\mathbf{0}$ and $\mathbf{1}$ for real zero and all-ones vectors
of the appropriate length.

A \emph{mask} $s\in\F^n$ specifies a monomial: $s_i=1$ exactly
when the monomial contains the factor $x_i$. A subset of
$[n]=\{1,\ldots,n\}$ can also denote its indicator mask. The
corresponding character is
\[
 \chi_s(\mathbf{x})
 =\prod_{i=1}^n x_i^{s_i}=(-1)^{s\cdot u},
\]
where the dot product is over $\F$. The zero mask $0$ represents
the constant monomial $1$. For $1\le i\le n$, $e_i$ is the binary
unit vector at coordinate $i$ and represents the singleton $x_i$.
For disjoint coordinate blocks with masks
$s\in\mathbb{F}_2^n$ and $t\in\mathbb{F}_2^m$,
$(s,t)$ denotes their concatenation, so that
\[
\chi_{(s,t)}(\mathbf{x},\mathbf{z})
=\chi_s(\mathbf{x})\chi_t(\mathbf{z}).
\]On the cube,
$\chi_s\chi_t=\chi_{s+t}$, with mask addition over $\F$.
We write $\E[h]$ for the uniform mean of a cube function $h$.
A subscript identifies the variables being averaged with other
coordinates held fixed, or specifies a random variable whose
distribution is used. Conditional expectations on the cube use
the uniform cube measure unless stated otherwise.

Every real-valued function
$g:\{-1,+1\}^n\to\mathbb{R}$
has a unique Fourier expansion 
\[
g(\mathbf{x})=\sum_{s\in\F^n}\widehat g(s)\chi_s(\mathbf{x}),\qquad
\widehat g(s)=2^{-n}\sum_{\mathbf{x}\in\{-1,+1\}^n}g(\mathbf{x})\chi_s(\mathbf{x}).
\]

\begin{definition}[Fourier spectrum, Fourier support]
The Fourier spectrum or Fourier support of a real-valued
function $g$ on the Boolean cube is the set of indices
of its nonzero Fourier coefficients,
\[
W_g=\{s\in\mathbb{F}_2^n:\widehat{g}(s)\neq 0\}.
\]
Here ``spectrum'' or ``support'' always refers to this index set, rather than to the coefficient values.
\end{definition}

For a bipolar Boolean function $h:\{-1,+1\}^n\to\{-1,+1\}$, the above definition applies directly, and we denote its Fourier support by $W_h$.

\begin{definition}[Sign representation]\label{def:signrep}
A real multilinear polynomial $p$ is a \emph{strict (polynomial) sign representation}
of $h$ if $h(\mathbf{x})p(\mathbf{x})>0$ at every cube vertex. Equivalently,
$\sgn p(\mathbf{x})=h(\mathbf{x})$ everywhere, with $p(\mathbf{x})\ne0$ everywhere.
Under \emph{Saks' non-strict convention}, $p(\mathbf{x})\ge0$ when $h(\mathbf{x})=+1$
and $p(\mathbf{x})<0$ when $h(\mathbf{x})=-1$; zeros are permitted only at positive
vertices. %
\end{definition}

\begin{definition}[Monomial support and density]\label{def:support}
For $p=\sum_{s\in\F^n}a_s\chi_s$, its \emph{monomial support} is
$\supp(p)=\{s\in\F^n:a_s\ne0\}$, and its \emph{density} is
$|\supp(p)|$. The \emph{minimum density} and \emph{Fourier-restricted
minimum density} of $h$, respectively, are
\[
d(h)=\min_{p:\,hp>0}|\supp(p)|,\qquad
 d_{\mathrm{in}}(h)=\min_{\substack{p:\,hp>0\\\supp(p)\subseteq W_h}}|\supp(p)|,
\]
where $hp>0$ means pointwise strict positivity on the cube.
Throughout this paper, both quantities use strict sign representations. The exact Fourier polynomial of $h$ is itself a strict
representation, so $d(h)\le d_{\mathrm{in}}(h)\le|W_h|$.
\end{definition}

\begin{definition}[Minimum-density representation]\label{def:mdr}
A \emph{minimum-density representation}  of $h$ is a strict sign representation $p$ satisfying $|\supp(p)|=d(h)$.
\end{definition}

For a nonempty set $B\subseteq\F^n$, its affine hull (over $\F$) is
\[
\aff(B)=b_0+\operatorname{span}_{\F}\{b+b_0:b\in B\},\qquad b_0\in B.
\]
The expression does not depend on the choice of $b_0$. The span
of the differences is the direction space of $\aff(B)$. Its
dimension is $\dim\aff(B)$, and its codimension in $\F^n$ is
$n-\dim\aff(B)$. For bipolar vertices, we take the affine hull
of their binary encodings and identify it with the corresponding
set of bipolar vertices. The affine Fourier dimension of $h$
is $\dim\aff(W_h)$.

The Walsh--Hadamard matrix $D$ has rows indexed by cube vertices
and columns by masks, with $D_{\mathbf{x},s}=\chi_s(\mathbf{x})$.
The submatrix $D_S$ retains the columns indexed by $S$. The truth
vector $\mathbf{h}$ lists the values of $h$ in the same row order.
Thus $D_S\mathbf{w}$ lists the values on the cube of a polynomial
whose coefficients on $S$ are given by $\mathbf{w}$. Vector
inequalities are entrywise, and
$\odot$ denotes entrywise multiplication.

\begin{lemma}[Elementary affine-support containment]
\label{lem:contain}
If a strict sign representation of $h$ has support $S$, then
$W_h\subseteq\aff(S)$; in particular
$d(h)\ge1+\dim\aff(W_h)$.
\end{lemma}

\begin{proof}
Let $p$ be a strict sign representation of $h$ with support $S$.
Since $p$ is nonzero on the Boolean cube, the set of
values attained by $p^2$ is finite and strictly positive.
Hence, by polynomial interpolation, there exists a
polynomial $H$ such that $H(p(\mathbf{x})^2)=|p(\mathbf{x})|^{-1}$ for every $\mathbf{x}$ on the Boolean cube. 
Hence, $h(\mathbf{x})=\operatorname{sgn}(p(\mathbf{x}))=p(\mathbf{x})H(p(\mathbf{x})^2)$ establishing that  $h$ is an odd polynomial in $p$:
\[
h=\sum_{j=0}^{m}a_jp^{2j+1}.
\]
Writing $p=\sum_{s\in S}c_s\chi_s$, each monomial
appearing in the expansion of $p^{2j+1}$ is a product
of an odd number of characters from $S$.
Since  $\chi_{s_1}\cdots\chi_{s_{2j+1}} =\chi_{s_1+\cdots+s_{2j+1}}$, 
and every odd sum of elements of $S$ belongs to
$\aff(S)$ over $\mathbb F_2$, it follows that
\[
W_h\subseteq\aff(S).
\]
Finally, fixing any $s_0\in S$, the affine hull
$\aff(S)$ is generated by at most $|S|-1$
difference vectors $s+s_0$. Hence
\[
\dim\aff(W_h)\le\dim\aff(S)\le |S|-1.
\]
Taking a minimum-density sign representation gives
$d(h)\ge1+\dim\aff(W_h)$.
\end{proof}

\section{A seven-variable counterexample}\label{sec:base}

We construct a counterexample by starting from a potential
minimum-density sign representation. Consider the multilinear
polynomial
\begin{equation}\label{eq:p}
p(\mathbf{x})=-8+15x_1+11x_2+5x_3+15x_4
+13x_5+5x_6+2x_7-3x_1x_2,
\end{equation}
and define the Boolean function $f$ by
$f(\mathbf{x})=\sgn p(\mathbf{x})$.
The Fourier expansion of $f$ is given in
Appendix~\ref{app:base-analytic}. Note that, since $p$ is odd-valued on the Boolean cube, it never vanishes and is therefore a strict sign representation of $f$ with nine monomials. Notably, it contains the
monomial $x_1x_2$, whose Fourier coefficient in $f$ is zero. We also give a second strict sign representation $q$ with ten monomials, all belonging to the Fourier
support of $f$:
\begin{equation}\label{eq:q}
q(\mathbf{x})=-10+19x_1+15x_2+5x_3+20x_4
+16x_5+8x_6+2x_7-3x_1x_2x_3+2x_1x_4.
\end{equation}

As verified in Appendix~\ref{app:base-analytic},
we have $fp\geq 1$, $fq\geq 2$, $\max p=55$,
$\max q=74$, and $f$ has exactly $50$ positive vertices. Since the constant monomial and all seven
single-variable monomials $x_1,\dots,x_7$ have nonzero Fourier coefficients, and every
monomial is a product of some of $x_1,\dots,x_7$, we have $\dim\aff(W_f)=7$.

\begin{theorem}[Seven-variable base instance]\label{thm:base}
Let $f=\sgn p$, where $p$ is given by \eqref{eq:p}.
Then
\[
d(f)=9,\qquad d_{\mathrm{in}}(f)=10.
\]
\end{theorem}

\begin{proof}
The polynomials $p$ and $q$ establish the upper bounds
$d(f)\leq 9$ and $d_{\mathrm{in}}(f)\leq 10$, respectively.
The corresponding lower bounds are established analytically
in Appendix~\ref{app:base-analytic}.
\end{proof}

\begin{remark}
\label{rem:f_monotone}
The function $f$ is monotone with respect to the order
$-1<+1$. Indeed, changing $x_1$ or $x_2$ from $-1$ to $+1$
increases $p$ by $2(15-3x_2)>0$ or $2(11-3x_1)>0$,
respectively. Each remaining variable appears only as a
singleton with a positive coefficient. Thus $p$ is increasing
in every coordinate, and consequently $f$ is monotone.
\end{remark}
\begin{remark}
\label{rem:positive_affine_hull}
Furthermore, $f$ takes the value $+1$ at the all-positive
vertex and its seven single-coordinate-flip neighbors,
where $p$ takes the values $55,31,39,45,25,29,45,51$,
respectively. Since these eight vertices are affinely
independent under the binary encoding, the affine hull
of the positive vertices of $f$ is the entire Boolean cube.
\end{remark}

\section{Counterexamples in every dimension $n\ge7$}\label{sec:extension}
Put $n=7+m$ and define
\begin{equation}\label{eq:Pm_and_Gm_defined}
 P_m(\mathbf{x},\mathbf{z})=p(\mathbf{x})+28\sum_{j=1}^m(z_j-1),\qquad G_m=\sgn P_m.
\end{equation}
Since $p\le55$, a single $z_j=-1$ makes $P_m\le-1$; hence
\begin{equation}\label{Gm_as_partialfunction}
G_m(\mathbf{x},\mathbf{z})=\begin{cases}f(\mathbf{x}),&z_1=\cdots=z_m=1,\\-1,&\text{otherwise.}\end{cases}
\end{equation}
The next lemmas exclude shorter representations that may use entirely different monomials.
\begin{lemma}[Zero-sum row partition]
\label{lem:zero_sum_partition}
Let $n\geq 1$, let $D$ be the $2^n\times 2^n$
Walsh--Hadamard matrix, and let $D_S$ be a restriction
of $D$ to at most $n+2$ columns, excluding the constant
column. Suppose $D_S$ contains $n$ columns such that no
one of them is the entrywise product of a subset of the
others. Then the rows of $D_S$ can be partitioned into
blocks of at most four rows, each satisfying
\[
    \mathbf{1}^{\top}B_i=\mathbf{0}^{\top}.
\]
\end{lemma}

\begin{proof}
Without loss of generality, let the $n$ columns specified
in the hypothesis be the first $n$ columns of $D_S$,
denoted by $\mathbf{c}_1,\ldots,\mathbf{c}_n$.
By hypothesis, the entrywise product of any nonempty
subset of these columns cannot equal $\mathbf{1}$.
Since every such product is itself a column of $D$,
it is orthogonal to the constant column and hence
has entry sum zero.

Let $c_i(\mathbf{x})$ be the value of the $i$th selected
monomial at the input $\mathbf{x}$. For any prescribed
sign pattern $\mathbf{t}\in\{-1,+1\}^n$, the number of inputs with $c_i(\mathbf{x})=t_i$ for every $i$ is
\[
    \sum_{\mathbf{x}\in\{-1,+1\}^n}
    \prod_{i=1}^n\tfrac12(1+t_i c_i(\mathbf{x}))
    =1.
\] 
Indeed, upon expansion, each nonempty product of
selected monomials is a nonconstant Walsh monomial
and sums to zero over the cube. Only the constant
term $2^{-n}$ contributes. \\
Thus every sign pattern in the first $n$ columns occurs in exactly one row. Let $\mathbf{r}_1$ be the all-ones row given by the all-positive input, and let $\mathbf{r}_2$ be the unique row whose first $n$ entries are all $-1$.

Since every sign pattern in the first $n$ columns
occurs exactly once, the rows of $D_S$ are distinct.
Let $G$ denote the set of these rows.
Since the first $n$ columns correspond to
multiplicatively independent monomials, each
additional column is an entrywise product of
a subset of these columns.
Consequently, the entrywise product of any two
rows is again a row of $D_S$: the product of
their first $n$ entries determines a unique row,
and the remaining entries agree with those of
this row by the multiplicative dependencies
of the additional columns.
Thus $G$ is a group under entrywise multiplication,
with $\mathbf{r}_1=\mathbf{1}$ as its identity
and each row being its own inverse.

We now construct a subgroup $R$ of $G$ consisting
of at most four rows whose sum is zero, which allows us to identify row submatrices of $D_S$  with the desired property.  We distinguish two cases.

\medskip
\noindent
\textbf{Case (I): $\mathbf{r}_2=-\mathbf{1}$.}
In this case,  $R=\{\mathbf{r}_1,\mathbf{r}_2\}$
is a subgroup of $G$ consisting of two distinct
rows, with $\sum_{\mathbf{r}\in R}\mathbf{r}=\mathbf{0}$.%

\medskip
\noindent
\textbf{Case (II): $\mathbf{r}_2\neq-\mathbf{1}$.}
We construct a four-row matrix $B$ with
$\mathbf{r}_1$ and $\mathbf{r}_2$ as its first
two rows. We choose $\mathbf{r}_3$ from $D_S$
as described below and set
$\mathbf{r}_4=\mathbf{r}_2\odot\mathbf{r}_3$,
which is also a row of $D_S$.

Considering a column $j$, let
$a_j=(\mathbf{r}_2)_j$ and
$b_j=(\mathbf{r}_3)_j$.
The sum in that column of $B$ is
\[
    1+a_j+b_j+a_jb_j=(1+a_j)(1+b_j).
\]
For columns $j \le n$, the column sum is zero as $a_j=-1$. Let the remaining columns be indexed by $j_1$ and $j_2$: a column with either $a_{j_1}=-1$ or  $a_{j_2}=-1$  will have zero sum irrespective of $\mathbf{r}_3$ choice. For all  $k\in\{1,2\}$, where we have $a_{j_k}=+1$, we look for a row $\mathbf{r}_3$ with $b_{j_k} =-1$. The possible sign configurations are shown below (X indicates arbitrary choice).
\[
\begin{array}{c|cc}
\text{(i)} & j_1 & j_2 \\ \hline
a          & +1  & +1  \\
b          & -1  & -1
\end{array}
\qquad
\begin{array}{c|cc}
\text{(ii)} & j_1 & j_2 \\ \hline
a           & +1  & -1  \\
b           & -1  & \text{X}
\end{array}
\qquad
\begin{array}{c|cc}
\text{(iii)} & j_1 & j_2 \\ \hline
a            & -1  & +1  \\
b            & \text{X}  & -1
\end{array}
\qquad
\begin{array}{c|cc}
\text{(iv)} & j_1 & j_2 \\ \hline
a           & -1  & -1  \\
b           & \text{X}  & \text{X}
\end{array}
\]
The combination (iv) leads to $|R|=2$ and is covered by Case (I) above.  If one additional column requires it (ii or iii), half the rows have entry $-1$ due to the orthogonality to the constant column. If two additional columns $\mathbf{c}$ and $\mathbf{d}$ both require it (i), the number of rows with entry $-1$ in both is $\tfrac14(\mathbf{1}-\mathbf{c})^\top(\mathbf{1}-\mathbf{d})
=2^{n-2}$ by orthogonality. In either case, a row $\mathbf{r}_3$ satisfying all the required conditions exists. Thus we have $\sum_{i=1}^{4}\mathbf{r}_i=\mathbf{0}$ as sought. The uniqueness of each $\mathbf{r}_i \in B$ follows from these observations: as $\mathbf{r}_2\neq-\mathbf{1}$, there is at least one additional column in which $\mathbf{r}_2$ has entry $+1$ and $\mathbf{r}_3$ has entry $-1$.
Hence $\mathbf{r}_3$ differs from both $\mathbf{r}_1$ and $\mathbf{r}_2$. Thus, $R=\{\mathbf{r}_1,\mathbf{r}_2, \mathbf{r}_3,\mathbf{r}_4\}$ is a 4-element subgroup of $G$ generated by $\mathbf{r}_2$ and $\mathbf{r}_3$,
with the property $\sum_{\mathbf{r}\in R}\mathbf{r}=\mathbf{0}$.

\medskip
In either case, we have a subgroup $R$ of $G$
with $|R|\leq 4$ and zero row sum.
For any $\mathbf{u}\in G$, the coset
\[
    \mathbf{u}R
    =\{\mathbf{u}\odot\mathbf{r}:\mathbf{r}\in R\}
\]
contains $|R|$ distinct rows, and has a zero row sum, because
\[
    \sum_{\mathbf{v}\in\mathbf{u}R}\mathbf{v}
    =\mathbf{u}\odot
      \sum_{\mathbf{r}\in R}\mathbf{r}
    =\mathbf{0}.
\]

Since the distinct cosets of a subgroup partition
its parent group, the cosets of $R$ in $G$
partition the rows of $D_S$ into blocks of
at most four rows, each having zero columnwise sum.

\end{proof}

\begin{lemma}[Constant forcing]
\label{lem:constant_forcing}
Let $f:\{-1,+1\}^n\to\{-1,+1\}$, with $n\geq 1$,
be a Boolean function, and let $q$ be a strict
sign representation of $f$ with monomial support $S$.
Further, suppose that $\operatorname{rank}_{\mathbb{F}_2}(S)=n$ and $|S|\leq n+2$. Then, if $|\E[f]|>\frac{1}{2}$,
 $q$ must contain a constant term, i.e., $0\in S$.
\end{lemma}

\begin{proof}
Suppose, for contradiction, that $0\notin S$.
By Lemma~\ref{lem:zero_sum_partition},
the rows of $D_S$ can be partitioned into
blocks $B_1,\ldots,B_k$, each containing
at most four rows and satisfying $\mathbf{1}^{\top}B_i=\mathbf{0}^{\top}$.
Let $\mathbf{f}_i$ denote the restriction of the truth
vector $\mathbf{f}$ to the rows of block $B_i$.
Since $q$ is a strict sign representation of $f$, there
exists a coefficient vector $\mathbf{w}$ satisfying
$\operatorname{diag}(\mathbf{f})D_S\mathbf{w}>\mathbf{0}$. In particular,
\[
    \operatorname{diag}(\mathbf{f}_i)B_i\mathbf{w}>\mathbf{0}
    \qquad \text{for every } i.
\]

\noindent
Suppose that all entries of $\mathbf{f}_i$ have the
same sign, i.e., $\mathbf{f}_i=\sigma\mathbf{1}$, $\sigma\in\{-1,+1\}$, then $\sigma B_i\mathbf{w}>\mathbf{0}$.
Premultiplying this by $\mathbf{1}^{\top}$ yields
\[
    0<
    \sigma\mathbf{1}^{\top}B_i\mathbf{w}
    =0,
\]
which is a contradiction. Thus, each block must contain at least one
positive and at least one negative entry of $\mathbf{f}$.
Let $N_i$ denote the number of rows in block
$B_i$, and let $k$ denote the number of blocks.
Since the blocks partition the rows of $D_S$
and each block contains at most four rows,
we have $N_1+N_2+\ldots+N_k = 2^n \le 4k$. Hence, $k\geq 2^{n-2}$. \vspace{4mm} 

Now, let $N_+$ and $N_-$ denote the numbers of
positive and negative entries of $\mathbf{f}$,
respectively. Since each block contains
at least one entry of each sign,
\[
    \min(N_+,N_-)\geq k\geq 2^{n-2}.
\]
Using $N_++N_-=2^n$, we obtain
\[
    |\E[f]|
    =2^{-n}|N_+-N_-|
    =1-2^{1-n}\min(N_+,N_-)
    \leq \frac{1}{2},
\]
contradicting the hypothesis. Therefore, $0\in S$, i.e., $q$ contains the constant term.
\end{proof}

\begin{remark}[Unbalancedness threshold of $f$]
The strict inequality $|\E[f]|>1/2$ in the 
constant forcing lemma is essential. Consider the polynomial
    $p(x_1,x_2)=x_1+x_2+x_1x_2$. It is a strict sign-representation of $f = \sgn p$ with $\operatorname{rank}_{\mathbb F_2}(S)=2$ and  $|\E[f]|=\frac{1}{2}$ since  it takes the value of $+1$ at $(1,1)$ and $-1$ elsewhere. 
Nevertheless, $p$ has no constant term. Thus, the threshold
$1/2$ is sharp, and the strict inequality in the hypothesis
cannot be replaced by a non-strict one.
\end{remark}
 
\begin{lemma}[Compression on the positive affine hull]\label{lem:const_compress}
In independent bipolar coordinates, let
\[
q(\mathbf{y})=c+\sum_{i=1}^n a_i y_i
+b\overbrace{\prod_{i\in C}y_i}^{M(\mathbf{y})},
\]
where $c\neq 0$, every $a_i\neq 0$, and
$|C|\geq 2$ whenever $b\neq 0$. Let $A=\{\mathbf{y}:q(\mathbf{y})>0\}\ne\varnothing$ and $L=\aff(A)$ have codimension $r$. Then at least $r$ of the displayed nonconstant characters are constant on $L$, and restricting $q$ to $L$ reduces its monomial count by at least $r$.
\end{lemma}

\begin{proof}
The proof strategy is to start with vertices in $A$ and apply flips that preserve positivity. Differences between the resulting vertices give directions in $\operatorname{aff}(A)$. By identifying the singleton and product monomials that are constant on $A$, we show that these directions span the direction space of
$\operatorname{aff}(A)$.

Without loss of generality, we negate individual
coordinates as necessary so that all $a_i>0$.
We denote the direction space of $L$ under the
binary encoding by $V$.

Let $J$ be the set of indices $i$ for which
$y_i=-1$ in at least one vertex of $A$.
Thus, for every $i\notin J$, the singleton
monomial $y_i$ is constant at $+1$ on $A$,
and hence on $L$. We partition $J$ into
$J_0=J\setminus C$ and $J_C=J\cap C$,
according to whether the corresponding variables
appear in the product monomial%
\footnote{If the product term is absent, $C=\varnothing$.}.

\paragraph{1. Coordinates outside $C$.}
For each $i\in J_0$, choose $\mathbf{v} \in A$ with $v_i=-1$.
Let $\mathbf{w}$ be obtained from $\mathbf{v}$ by setting coordinate $i$ to $+1$.
This strictly increases $q$, so $\mathbf{w} \in A$. Since $\mathbf{v}$ and
$\mathbf{w}$ differ only in coordinate $i$, we have $e_i\in V$. Thus the coordinates outside $C$ contribute
$|J_0|$ independent directions.

\paragraph{2. Coordinates inside $C$.}
If $J_C=\varnothing$, all coordinates in $C$ are fixed at $+1$
and contribute no directions. Assume henceforth that
$J_C\ne\varnothing$. Observe that starting from any vertex in $A$, we may set every coordinate outside $C$ to $+1$ while preserving positivity. Within $C$, changing two negative coordinates to $+1$ preserves the product term and strictly increases the linear part.  Repeating the pair flips until fewer than two negative coordinates remain gives $(1,\ldots,1)$ from an even-parity vertex and a vertex with exactly one negative coordinate in $C$ from an odd-parity vertex \footnote{Here the parity of
a vertex refers to the number of its negative coordinates in $C$}. In both cases the resulting vertex belongs to $A$. We now consider which parities occur among the vertices in $A$.

To guarantee linear independence of the resulting directions, we use a common reference index $j\in J_C$, chosen to minimize $a_j$. We distinguish three cases according to the values of $M$ on $A$.

\medskip
\noindent
\textbf{Case 1: $M(\mathbf{y})=+1$ for all $\mathbf{y}\in A$.}

The reduction described above gives
$\mathbf{1}\in A$.
For each $i\in J_C\setminus\{j\}$, choose a
vertex $\mathbf{v}\in A$ with $v_i=-1$.
Set all coordinates outside $C$ to $+1$ and
flip pairs of negative coordinates within $C$
to $+1$, keeping coordinate $i$ negative,
until exactly two negative coordinates remain (this must happen since $M(\mathbf{y})=+1$).
Denote the resulting vertex by $\mathbf{u}\in A$, whose
only negative coordinates are $i$ and $k$.
If $k=j$, we simply set $\mathbf{w}=\mathbf{u}$.
Otherwise, since $i\neq j$ and $k\neq j$,
we have $u_j=+1$.
We obtain $\mathbf{w}$ from $\mathbf{u}$ by changing coordinate
$k$ to $+1$ and coordinate $j$ to $-1$.
This preserves the product monomial and changes
the linear part by $2(a_k-a_j)\geq 0$,
since $k\in J_C$ and $a_j$ is minimal on $J_C$.

In either case, we obtain a vertex $\mathbf{w}\in A$
whose only negative coordinates are $i$ and $j$.

The difference between $\mathbf{w}$ and $\mathbf{1}$
under the binary encoding gives
$e_i+e_j\in V$.
These $|J_C|-1$ vectors are linearly independent,
since each vector $e_i+e_j$ has a nonzero entry
at coordinate $i$, where all the other vectors
have zero entries.

\medskip
\noindent
\textbf{Case 2: $M(\mathbf{y})=-1$ for all $\mathbf{y}\in A$.}

For each $i\in J_C$, choose a vertex
$\mathbf{v}\in A$ with $v_i=-1$.
Set all coordinates outside $C$ to $+1$ and
flip pairs of negative coordinates within $C$
to $+1$, keeping coordinate $i$ negative,
until it is the only negative coordinate. Denote the resulting vertex by $\mathbf{s}_i\in A$. Since this construction applies to every $i\in J_C$, in particular we have $\mathbf{s}_j\in A$.

For each $i\in J_C\setminus\{j\}$, the difference between $\mathbf{s}_i$ and $\mathbf{s}_j$ under the binary encoding gives an independent direction $e_i+e_j\in V$. If $J_C\setminus\{j\} = \varnothing$, $|J_C|=1$ and we do not get any direction. In either case, we can conclude that this process yields $|J_C|-1$ linearly
independent directions.

In both Cases 1 and 2, $M$ is constant on $A$.
Thus, for any two vertices $\mathbf{u},\mathbf{v}\in A$,
\[
    M(\mathbf{u})M(\mathbf{v})
    =\prod_{i\in C}u_iv_i=1.
\]
Hence, their binary difference has an even number
of nonzero entries within $C$. Since the coordinates
in $C\setminus J_C$ are fixed, every direction
$d\in V$ satisfies $\sum_{i\in J_C}d_i=0 \pmod{2}$. This linear constraint allows at most $|J_C|-1$ independent directions within $C$.
Since  we have constructed this many
independent directions, the coordinates in $C$
contribute exactly $|J_C|-1$ directions.

\medskip
\noindent
\textbf{Case 3: $M(\mathbf{y})$ takes both values on $A$.}
\begin{enumerate}[label=(\roman*)]
    \item Starting from a vertex $\mathbf{y}^+\in A$ where $M(\mathbf{y}^+)=+1$, the reduction described above gives $\mathbf{1}\in A$.
    \item Starting from a vertex $\mathbf{y}^-\in A$ where $M(\mathbf{y}^-)=-1$, the construction in Case 2 gives a singleton vertex
$\mathbf{s}_\ell\in A$ for some $\ell\in J_C$. If $\ell = j$, 
automatically we have $\mathbf{s}_j\in A$. Otherwise, moving its negative entry  to coordinate $j$ preserves the product monomial and changes the linear part by
$2(a_\ell-a_j)\geq 0$ leading to $\mathbf{s}_j\in A$. In either case the difference of $\mathbf{s}_j$ from $\mathbf{1}$ under the binary encoding gives $e_j\in V$. If $J_C=\{j\}$, this is the only independent direction within $C$ and we are done.

    \item Otherwise, for each $i\in J_C\setminus\{j\}$, choose a vertex $\mathbf{v}\in A$ with $v_i=-1$.
    
\begin{itemize}
\item If $M(\mathbf{v})=+1$, the construction in Case 1 gives a vertex whose only negative coordinates are $i$ and $j$. Its difference from $\mathbf{1}$ under the binary encoding gives
$e_i+e_j\in V$, and since $e_j\in V$,
we obtain $e_i\in V$.

\item If $M(\mathbf{v})=-1$, the construction in Case 2 gives the singleton vertex $\mathbf{s}_i\in A$. Its difference from $\mathbf{1}$ under the binary encoding directly gives $e_i\in V$.
\end{itemize}  %
\end{enumerate}  %

Thus $V$ contains all unit directions indexed
by $J_C$. Since the coordinates in $C\setminus J_C$
are fixed on $L$, the coordinates in $C$ contribute
exactly $|J_C|$ independent directions.

\paragraph{3. Merging monomials into the constant term.}
Let $\epsilon=1$ if $J_C\ne\varnothing$ and $M$ is
constant on $A$ (Cases 1 and 2), and let $\epsilon=0$
otherwise.

The coordinates outside $C$ contribute exactly
$|J_0|$ independent directions, and those inside $C$
contribute exactly $|J_C|-\epsilon$ independent
directions. Since the directions constructed in
these two groups have disjoint coordinate supports
we have
\[
\dim L=|J_0|+|J_C|-\epsilon=|J|-\epsilon.
\]
Thus the codimension of $L$ is
\[
r=n-\dim L=n-|J|+\epsilon.
\]

For each $i\notin J$, the coordinate $y_i$ equals $+1$ on $A$
and hence on its affine hull $L$. Thus the $n-|J|$ singleton
characters indexed outside $J$ are constant on $L$.
When $\epsilon=1$, $M$ is constant on $A$.
Since the constancy of $M$ corresponds to an affine
constraint over $\mathbb F_2$ under the binary encoding,
$M$ is also constant on $L$, equal to $+1$ in Case 1
and $-1$ in Case 2.

In total, at least $r$ of the displayed nonconstant characters
become constant on $L$. These terms combine with the existing
constant term $c$ of $q$ into at most one term, so restricting $q$ to $L$
reduces its monomial count by at least $r$. Further collisions
can only save more.

\end{proof}

\begin{theorem}[Infinite family of monotone counterexamples]
\label{thm:family}
For every $m\ge0$, the function $G_m$ defined in
\eqref{Gm_as_partialfunction} is monotone, depends on all $n=7+m$
variables, and satisfies
\[
\boxed{d(G_m)=n+2,\qquad d_{\mathrm{in}}(G_m)=n+3.}
\]
\end{theorem}

\begin{proof}
The case $m=0$ follows from Theorem~\ref{thm:base} with polynomials $p$ \eqref{eq:p} and $q$ \eqref{eq:q}.
So, suppose $m\ge1$ and remember that $G_m$ is defined as:

\begin{equation}\label{eq:Pm_and_Gm_again}
P_m(\mathbf{x},\mathbf{z})=p(\mathbf{x})+28\sum_{j=1}^m(z_j-1),\qquad G_m=\sgn P_m.
\end{equation}

\medskip
\noindent
\textbf{Part 1 [Monotonicity and variable relevance].}

The conjunction form~\eqref{Gm_as_partialfunction}, together with
the monotonicity of $f$ (Remark~\ref{rem:f_monotone}), establishes the monotonicity
of $G_m$. All seven singleton Fourier coefficients of $f$ are nonzero (Section~\ref{sec:base}), so $f$ depends on each of $x_1,\dots,x_7$. Since $G_m(\mathbf{x},\mathbf{1})=f(\mathbf{x})$,
every original variable remains relevant on the flat
$\mathbf{z}=\mathbf{1}$.
Moreover, for any positive
input of $f$, changing any single $z_j$ from $+1$
to $-1$, while keeping the other $z$-variables
at $+1$, changes the output of $G_m$ from $+1$
to $-1$. Hence $G_m$ depends on all $n$ variables.

\medskip
\noindent
\textbf{Part 2 [Fourier support and affine dimension].}

Let
\[
I_m(\mathbf{z})=\frac{1}{2^m}\prod_{j=1}^{m}(1+z_j).
\]
$G_m$ is equivalently given by the exact interpolating multilinear polynomial:
\begin{equation}
\label{eq:Gm_as_prod}
  G_m(\mathbf{x},\mathbf{z})=-1+I_m(\mathbf{z})\cdot\bigl(f(\mathbf{x})+1\bigr).  
\end{equation}

Using the exact multilinear representation of $f$
given in~\eqref{eq:f_exact}, we expand the
right-hand side of~\eqref{eq:Gm_as_prod}. 
Expansion of $I_m(\mathbf{z})$ produces every
possible monomial in the $z$-variables, including the
constant monomial, exactly once and with coefficient
$2^{-m}$. The  expansion of $f(\mathbf{x})+1$
has the same coefficients as that of $f(\mathbf{x})$,
except for the constant coefficient, which becomes
$\widehat f(0)+1$.

Since the $x$-variables and the $z$-variables are
disjoint, each pair consisting of an $x$-monomial
and a $z$-monomial produces a distinct combined
monomial. The resulting multilinear polynomial agrees exactly with $G_m=\sgn P_m$ on the Boolean cube and hence
is the unique Fourier expansion of $G_m$.
Thus, for an $x$-mask $s\in\F^7$ and
a $z$-mask $t\in\F^m$, we can directly read off
the Fourier coefficients of $G_m$:
\[
\widehat G_m(s,t)=
\begin{cases}
2^{-m}\widehat f(s),
    & s\ne0,\ t=0 \quad (x\text{-only}),\\
2^{-m}\widehat f(s),
    & s\ne0,\ t\ne0 \quad (\text{mixed }xz),\\
2^{-m}\bigl(\widehat f(0)+1\bigr),
    & s=0,\ t\ne0 \quad (z\text{-only}),\\
2^{-m}\bigl(\widehat f(0)+1\bigr)-1,
    & s=t=0 \quad (\text{constant}).
\end{cases}
\]

Multiplying by $2^n=2^{7+m}$ and using
$2^7\widehat f(0)=-28$ from the expansion of $f$ \eqref{eq:f_exact}, we obtain
\[
2^n\widehat G_m(s,t)=
\begin{cases}
2^7\widehat f(s),&s\ne0,\\
100,&s=0,\ t\ne0,\\
100-2^n,&s=t=0.
\end{cases}
\]

For $s=0$, the base coefficient $\widehat f(0)=-28/128$
is nonzero, and every $t$ gives a nonzero coefficient
of $G_m$, since $100\ne0$ and $100-2^n\ne0$. Hence
\[
W_{G_m}=W_f\times\F^m.
\]
The constant monomial and all $x$- and $z$-singleton monomials
occur in the Fourier expansion of $G_m$. Thus $W_{G_m}$ contains
$0,e_1,\ldots,e_n$. The singleton masks span $\F^n$, and the
presence of the zero mask gives
\[
\aff(W_{G_m})=\operatorname{span}(W_{G_m})=\F^n.
\]
Hence the affine Fourier dimension of $G_m$ is $n$.

\medskip
\noindent
\textbf{Part 3 [Upper bounds].}

By construction, the polynomial defined in \eqref{eq:Pm_and_Gm_again}, \eqref{eq:Pm_and_Gm_defined}
\[
P_m(\mathbf{x},\mathbf{z})=p(\mathbf{x})+28\sum_{j=1}^{m}(z_j-1)
\]
strictly represents $G_m$ and has $9+m=n+2$
monomials. Thus a minimum-density representation cannot have more terms, establishing
\[
d(G_m)\le n+2.
\]

Similarly, define
\[
Q_m(\mathbf{x},\mathbf{z})=q(\mathbf{x})+38\sum_{j=1}^{m}(z_j-1).
\]
At $\mathbf{z}=\mathbf{1}$, it equals $q(\mathbf{x})$; otherwise,
\[
Q_m(\mathbf{x},\mathbf{z})\le74-76=-2.
\]
Hence $Q_m$ strictly represents $G_m$ and has
$10+m=n+3$ monomials. Since $q$ is Fourier-supported with respect to $f$ (see Appendix~\ref{app:base-analytic})
and all support masks of $Q_m$ belong to $W_{G_m}=W_f\times\F^m$, we obtain the Fourier-restricted upper bound:
\[
d_{\mathrm{in}}(G_m)\le n+3.
\]

\medskip
\noindent
\textbf{Part 4 [Lower bounds].}

Let $H$ be an arbitrary strict sign representation of $G_m$
with support $S$, satisfying $|S|\le n+2$.
By Lemma~\ref{lem:contain},
\[
W_{G_m}\subseteq\aff(S).
\]
Since $\aff(W_{G_m})=\F^n$, we necessarily have
\[
\aff(S)=\F^n,  \qquad \operatorname{rank}_{\F}(S)=n.
\]
$G_m$ takes positive value at exactly 50 inputs,
whence
\[
\E[G_m]=100/2^n-1<-1/2
\]
for $n\ge8$. Thus Lemma~\ref{lem:constant_forcing} guarantees that $H$ contains a constant term. Hence mask $0\in S$, establishing that the affine span of $S$ coincides with its linear span. Removing the zero mask does not affect the linear span, so we can write
\[
\operatorname{span}(S\setminus\{0\})=\F^n.
\]
We can therefore select a basis $s_1,\ldots,s_n$ of $\F^n$
from the nonzero masks in $S$.
Define the monomial coordinates by
\[
y_i=\chi_{s_i}(\mathbf{x},\mathbf{z}),\qquad i=1,\ldots,n,
\]
and write $\mathbf{y}=\Phi(\mathbf{x},\mathbf{z})=(y_1,\ldots,y_n)$.
Under the binary encoding,
$\Phi$ is an invertible linear map because the masks $s_1,\ldots,s_n$ form a basis.
Let $\widetilde H(\mathbf{y})=H(\Phi^{-1}(\mathbf{y}))$. 

Since Part 3 establishes $d(G_m)\le n+2$, it suffices to consider strict sign representations of $G_m$ with at most $n+2$ monomials. Furthermore, due to constant-forcing
lemma (Lemma~\ref{lem:constant_forcing})  $0\in S$, therefore there is at most one nonzero mask besides the selected basis masks. If this additional mask occurs, its basis expansion
uses at least two masks, so its monomial becomes a product of
at least two $y_i$. Thus
\[
\widetilde H(\mathbf{y})=c+\sum_{i=1}^{n}a_i y_i
                 +b\prod_{i\in C}y_i,
\]
where $c\ne0$, every $a_i\ne0$, and the product term is either
absent or has $b\ne0$ and $|C|\ge2$. This is the form required by
Lemma~\ref{lem:const_compress}.

By Remark~\ref{rem:positive_affine_hull}, the affine hull of the positive vertices of $f$ is the entire seven-dimensional cube.
By the gating construction \eqref{Gm_as_partialfunction}, the positive
affine hull of $G_m$ in the original coordinates is therefore
\[
L=\{(\mathbf{x},\mathbf{1}):\mathbf{x}\in\{-1,+1\}^7\},
\]
which has codimension $m$. Since $H$ strictly represents $G_m$,
the positive set of $\widetilde H$ is the image under $\Phi$
of the positive set of $G_m$. The map $\Phi$ preserves affine
hulls and codimension, so the positive affine hull of
$\widetilde H$ is $\Phi(L)$ and has codimension $m$.
Lemma~\ref{lem:const_compress} now guarantees that at
least $m$ nonconstant monomials of $\widetilde H$
become constant when restricted to $\Phi(L)$.

To express the restriction in the original $x$-coordinates,
parametrize $\Phi(L)$ by $\mathbf{x}\mapsto\Phi(\mathbf{x},\mathbf{1})$. This gives
\[
\widetilde H\bigl(\Phi(\mathbf{x},\mathbf{1})\bigr)=H(\mathbf{x},\mathbf{1}).
\]

Every monomial of $\widetilde H$ that is constant on $\Phi(L)$ remains constant under this parametrization. Each remaining monomial in the $\mathbf{y}$-coordinates corresponds to a single monomial in the original $(\mathbf{x},\mathbf{z})$-coordinates.
Writing its original mask as $(s,t)$, its restriction to
$\mathbf{z}=\mathbf{1}$ gives
\[
\chi_{(s,t)}(\mathbf{x},\mathbf{1})
=\chi_s(\mathbf{x})\chi_t(\mathbf{1})
=\chi_s(\mathbf{x}).
\]
At least $m$ nonconstant monomials become constant under
this restriction. Together with the existing constant term,
they contribute at most one monomial. Thus
$H(\mathbf{x},\mathbf{1})$ has at most $|S|-m$ monomials.

Finally, $G_m(\mathbf{x},\mathbf{1})=f(\mathbf{x})$ for every $\mathbf{x}$ in the
seven-dimensional cube. Hence $H(\mathbf{x},\mathbf{1})$ is a strict
sign representation of $f$ on the entire cube. We can now establish the unrestricted and
Fourier-restricted lower bounds on the minimum density:

\begin{itemize}
\item \emph{Unrestricted lower bound.}
Suppose, for contradiction, that $d(G_m)\le n+1$.
Then we can choose $H$ with $|S|\le n+1$.
By the preceding compression argument,
$H(\mathbf{x},\mathbf{1})$ is a strict sign representation
of $f$ with at most
\[
|S|-m\le(n+1)-m=8
\]
monomials, contradicting $d(f)=9$ established in
Theorem~\ref{thm:base}.
Therefore,
\[
\boxed{d(G_m)\ge n+2.
}
\]
\item \emph{Fourier-restricted lower bound.}
Suppose, for contradiction, that $d_{\mathrm{in}}(G_m)
\le n+2$. Then we can choose $H$ with $|S|\le n+2$
and $S\subseteq W_{G_m}$.
Since $W_{G_m}=W_f\times\F^m$, each mask $(s,t)\in S$
restricts to a mask $s\in W_f$ when $\mathbf{z}=\mathbf{1}$.
Thus $H(\mathbf{x},\mathbf{1})$ is a Fourier-supported strict sign
representation of $f$. It has at most $(n+2)-m=9$ monomials,
contradicting $d_{\mathrm{in}}(f)=10$. Therefore,
\[\boxed{
d_{\mathrm{in}}(G_m)\ge n+3.
}\]
\end{itemize}

Combining these lower bounds with the upper bounds from Part 3 gives
\[
\boxed{d(G_m)=n+2,\qquad d_{\mathrm{in}}(G_m)=n+3.}
\]
\end{proof}

\begin{corollary}[Structural properties of the counterexample family]
\label{cor:mdr_structure}
For every $m \ge 0$, with $n=7+m$, the constructed
function $G_m$ and its representation $P_m$
have the following properties:

\begin{enumerate}
    \item $G_m$ is monotone and depends on all $n$ variables.

    \item Its Fourier support satisfies $W_{G_m}=W_f\times\F^m.$

    \item Its affine Fourier dimension is $n$, i.e., $\aff(W_{G_m})=\F^n.$
  
    \item Its minimum densities satisfy
    $d(G_m)=n+2$,  $d_{\mathrm{in}}(G_m)=n+3$.

    \item $P_m$ is a minimum-density representation of $G_m$.

    \item The support masks of $P_m$ have exactly one
    nonzero affine dependence.

    \item $P_m$ contains exactly one off-Fourier
    monomial, namely $x_1x_2$.
\end{enumerate}
\end{corollary}
\begin{proof}
Properties 1--4 were established in the proof of
Theorem~\ref{thm:family}, with the Fourier support
identity for $m=0$ holding trivially.

By construction, $P_m$ is a strict sign representation of $G_m$
with $n+2$ monomials. Since $d(G_m)=n+2$,
it is a minimum-density representation, establishing Property 5.

Furthermore,
\[
\operatorname{supp}(P_m)
=\{0,e_1,\ldots,e_n,e_1+e_2\}.
\]
Since $0,e_1,\ldots,e_n$ are affinely independent,
the unique nonzero affine dependence is
\[
0+e_1+e_2+(e_1+e_2)=0.
\]
This establishes Property 6.

Finally, by the Fourier support characterization
in Property 2, all support masks of $P_m$ except
$e_1+e_2$ belong to $W_{G_m}$. Hence
\[
\operatorname{supp}(P_m)\setminus W_{G_m}
=\{e_1+e_2\},
\]
establishing Property 7.
\end{proof}  

\section{Answers to Saks' questions}
\label{sec:answers}

We now collect the consequences of Theorem~\ref{thm:family} for the
questions of Saks~\cite[p.~227]{Saks}, under the strict sign
representation convention. The following lemma applies to any Boolean
function $h$ with a density gap.

\begin{lemma}[Intersection with the Fourier support]
\label{lem:intersection}
Suppose that $d(h)<d_{\mathrm{in}}(h)$, and let $r$ be any
minimum-density strict sign representation of $h$ with
support $S$. Then $h$
has no strict sign representation supported in $S\cap W_h$. In
particular, the spectral projection of $r$ onto $W_h$ does not
strictly sign-represent $h$.
\end{lemma}
\begin{proof}
Suppose that $h$ has a strict sign representation $r'$
supported in $S\cap W_h$. Then $r'$ is a Fourier-supported
representation with at most $|S|=d(h)$ monomials.
Consequently,
\[
d_{\mathrm{in}}(h)\leq |\operatorname{supp}(r')|
\leq |S|=d(h),
\]
contradicting the assumption that $d(h)<d_{\mathrm{in}}(h)$.

Since the spectral projection of $r$ onto $W_h$ has
support $S\cap W_h$, it cannot strictly sign-represent $h$
either.
\end{proof}

By Theorem~\ref{thm:family}, for every $n\ge7$ the monotone function
$G_m$ with $m=n-7$ satisfies $d(G_m)=n+2<n+3=d_{\mathrm{in}}(G_m)$.
Thus $G_m$ satisfies the hypothesis of
Lemma~\ref{lem:intersection} for every $n\ge7$, and the questions
are answered as follows.
\begin{itemize}
\item \emph{Question 2.21: is the minimum density always attained by a
representation supported in the Fourier support?} No. Every strict
sign representation of $G_m$ supported in $W_{G_m}$ has at least
$n+3$ monomials, one more than the minimum density.

\item \emph{Question 2.22, first part: if $r$ sign-represents a
function and has support $S$, must the function have a sign
representation supported in the intersection of $S$ with its Fourier
support?} No. By Lemma~\ref{lem:intersection}, this fails for every
minimum-density representation $r$ of $G_m$.

\item \emph{Question 2.22, second part: must the spectral projection
of $r$ onto the Fourier support sign-represent the function?} No,
again by Lemma~\ref{lem:intersection}. For example, the projection of
$P_m$ deletes only the term $-3x_1x_2$. At the vertex with
$x_1=x_4=-1$ and all other coordinates equal to $+1$, we have
$P_m=1$, whereas the projection takes the value $-2$.
\end{itemize}

\section{Discussion and further directions}

The constructed family demonstrates that minimum-density
strict sign representations need not be contained in the
Fourier support of the represented function, even for
monotone Boolean functions. The displayed minimum-density
representation $P_m$ has exactly one affine dependence
among its support masks and exactly one monomial outside
the Fourier support, namely $x_1x_2$.

We have also established that the same density gap holds
under Saks' non-strict sign convention, using a
computer-assisted proof based on an exact hitting-set
search for the seven-variable case and an analytical
extension to higher dimensions.
These results, together with further theoretical analysis
of the structural and symmetry properties of minimum-density
sign representations, will be presented in a companion report.

More broadly, understanding how monomials outside the
Fourier support contribute to density reduction may open
new avenues for improving the general upper bound on
the minimum density of polynomial sign representations.

\section*{Acknowledgments}
This work was supported by the JSPS KAKENHI Grants JP26K02973,  JP25H01236.

The author used OpenAI's ChatGPT to explore proof
strategies, develop and refine mathematical arguments, and prepare and revise the LaTeX manuscript. In particular, ChatGPT assisted with the analytical proof of the unrestricted seven-variable lower bound and the exposition of the compression lemma. Anthropic's Claude was also used to cross-check the proofs and suggest revisions and improvements. The author independently verified each proof and deliberately adopted a more detailed exposition to make the mathematical arguments accessible to a wider audience. The author takes responsibility for the mathematical claims and the final text.

\appendix
\section{Analytical proofs for the seven-variable counterexample}
\label{app:base-analytic}
\label{app:base-direct}

In this appendix, we establish the bounds $d(f)=9$ and
$d_{\mathrm{in}}(f)=10$ stated in Theorem~\ref{thm:base}.
Throughout the appendix, $p$ and $q$ denote the polynomials
given in \eqref{eq:p} and \eqref{eq:q}, respectively,
and $f=\sgn p = \sgn q$ as defined in Section~\ref{sec:base}.

For a monomial indexed by a subset \(S\subseteq\{1,\ldots,7\}\),
use its integer mask \(s=\sum_{i\in S}2^{i-1}\).
For example, \(0\) indexes the constant, \(3\) indexes
\(x_1x_2\), and \(24\) indexes \(x_4x_5\).
Encode vertices by the integer \(u=\sum_{i:x_i=-1}2^{i-1}\).
We identify binary vectors with their integer encodings
whenever convenient.
We write \(p(u)\), \(q(u)\), and \(f(u)\) for the values at this vertex.
Write \(s\cdot u\) for the dot product modulo two of the two bit vectors
and \(\chi_s(u)=(-1)^{s\cdot u}\) for the corresponding monomial.
The scaled Fourier coefficients are computed as
\[
 W(s)=128\,\widehat f(s)=\sum_{u=0}^{127}f(u)\chi_s(u).
\]

The Fourier expansion of $f$, which coincides with its unique exact multilinear interpolating polynomial, is given below. The coefficients inside the parentheses are the scaled Fourier coefficients $W(s)$.
\begingroup
\footnotesize
\begin{multline} \label{eq:f_exact}
f = \frac{1}{128}\Bigl(-28 + 52x_{1} + 40x_{2} + 16x_{3} + 56x_{4} + 44x_{5} + 16x_{6} + 8x_{7} - 4x_{2}x_{3} + 16x_{1}x_{4} + 12x_{2}x_{4} + 4x_{3}x_{4} + 12x_{1}x_{5} \\
+ 16x_{2}x_{5} - 4x_{2}x_{6} + 12x_{3}x_{6} + 4x_{4}x_{6} - 4x_{2}x_{7} + 4x_{3}x_{7} + 4x_{4}x_{7} + 4x_{6}x_{7} - 12x_{1}x_{2}x_{3} - 20x_{1}x_{2}x_{4} - 4x_{1}x_{3}x_{4} - 8x_{1}x_{2}x_{5} \\
- 4x_{2}x_{3}x_{5} - 24x_{1}x_{4}x_{5} - 12x_{2}x_{4}x_{5} - 12x_{3}x_{4}x_{5} - 12x_{1}x_{2}x_{6} - 4x_{1}x_{3}x_{6} - 4x_{1}x_{4}x_{6} - 4x_{2}x_{5}x_{6} + 4x_{3}x_{5}x_{6} - 12x_{4}x_{5}x_{6} \\
- 4x_{1}x_{2}x_{7} - 4x_{1}x_{3}x_{7} + 4x_{1}x_{4}x_{7} - 8x_{2}x_{4}x_{7} - 8x_{1}x_{5}x_{7} + 4x_{2}x_{5}x_{7} + 4x_{3}x_{5}x_{7} - 4x_{4}x_{5}x_{7} - 4x_{1}x_{6}x_{7} + 4x_{5}x_{6}x_{7} \\
+ 4x_{1}x_{2}x_{3}x_{5} - 28x_{1}x_{2}x_{4}x_{5} - 4x_{1}x_{3}x_{4}x_{5} - 8x_{1}x_{2}x_{3}x_{6} - 8x_{1}x_{3}x_{4}x_{6} + 4x_{2}x_{3}x_{4}x_{6} + 4x_{1}x_{2}x_{5}x_{6} + 4x_{1}x_{3}x_{5}x_{6} \\
- 8x_{2}x_{3}x_{5}x_{6} - 4x_{1}x_{4}x_{5}x_{6} - 8x_{3}x_{4}x_{5}x_{6} - 4x_{2}x_{3}x_{4}x_{7} + 4x_{1}x_{2}x_{5}x_{7} - 4x_{1}x_{3}x_{5}x_{7} - 4x_{1}x_{4}x_{5}x_{7} - 8x_{1}x_{3}x_{6}x_{7} \\
+ 4x_{2}x_{3}x_{6}x_{7} - 4x_{2}x_{4}x_{6}x_{7} - 4x_{3}x_{4}x_{6}x_{7} - 4x_{1}x_{5}x_{6}x_{7} + 8x_{3}x_{5}x_{6}x_{7} + 16x_{1}x_{2}x_{3}x_{4}x_{5} + 4x_{1}x_{2}x_{3}x_{4}x_{6} + 16x_{1}x_{2}x_{4}x_{5}x_{6} \\
- 4x_{2}x_{3}x_{4}x_{5}x_{6} + 4x_{1}x_{2}x_{3}x_{4}x_{7} + 8x_{1}x_{2}x_{4}x_{5}x_{7} - 4x_{2}x_{3}x_{4}x_{5}x_{7} + 4x_{1}x_{2}x_{3}x_{6}x_{7} + 4x_{1}x_{2}x_{4}x_{6}x_{7} - 4x_{1}x_{3}x_{4}x_{6}x_{7} \\
- 4x_{2}x_{3}x_{5}x_{6}x_{7} - 4x_{2}x_{4}x_{5}x_{6}x_{7} + 4x_{3}x_{4}x_{5}x_{6}x_{7} + 12x_{1}x_{2}x_{3}x_{4}x_{5}x_{6} + 4x_{1}x_{2}x_{3}x_{4}x_{5}x_{7} + 8x_{1}x_{2}x_{3}x_{4}x_{6}x_{7} \\
- 4x_{1}x_{2}x_{3}x_{5}x_{6}x_{7} + 4x_{1}x_{2}x_{4}x_{5}x_{6}x_{7} + 4x_{1}x_{3}x_{4}x_{5}x_{6}x_{7} - 8x_{2}x_{3}x_{4}x_{5}x_{6}x_{7} \Bigr)
\end{multline}
\endgroup

\subsection{Fourier data and upper bounds}
\label{subsec:four-variable-data}

Since \(p\) is odd-valued on the cube, it never vanishes and is a
strict nine-term representation of \(f=\sgn p\). We write \(p=C+R\), where
\[
 C=-8+15x_1+11x_2+15x_4+13x_5-3x_1x_2,\qquad
 R=5(x_3+x_6)+2x_7.
\]
For fixed \(x_1,x_2,x_4,x_5\), the values of \(R\) are
\(-12,-8,-2,2,8,12\), with multiplicities \(1,1,2,2,1,1\).
Table~\ref{tab:CM} gives $C$ and the sum $M$ of the eight values
of $f=\sgn(C+R)$ at those fixed coordinates. In both parts of the
table, the rows give $(x_1,x_2)$ and the columns give $(x_4,x_5)$.

\begin{table}[htbp]
\centering
\footnotesize
\begin{tabular}{c|rrrr}
\toprule
$C$ & $++$ & $+-$ & $-+$ & $--$\\
\midrule
$++$ & 43 & 17 & 13 & -13\\
$+-$ & 27 & 1  & -3 & -29\\
$-+$ & 19 & -7 & -11 & -37\\
$--$ & -9 & -35 & -39 & -65\\
\bottomrule
\end{tabular}
\qquad
\begin{tabular}{c|rrrr}
\toprule
$M$ & $++$ & $+-$ & $-+$ & $--$\\
\midrule
$++$ & 8 & 8 & 8 & -8\\
$+-$ & 8 & 0 & -4 & -8\\
$-+$ & 8 & -4 & -6 & -8\\
$--$ & -6 & -8 & -8 & -8\\
\bottomrule
\end{tabular}
\caption{Values of $C$ and sums $M$ of the eight values of $f$
obtained by varying $(x_3,x_6,x_7)$ are shown. Rows and columns are indexed by $x_1,x_2$ and $x_4,x_5$ value pair patterns, respectively.}
\label{tab:CM}
\end{table}

The table of $M$ gives the sum of $f$ values used to compute the conditional means over  $(x_3,x_6,x_7)$ \eqref{eq:x1x2x3x4_outside}.
For instance, at \(C=-3\), the positive residual outcomes are \(8,12\),
each occurring once.
The other six outcomes give negative values of
\(C+R\), so the entry of \(M\) is \(2-6=-4\).

If \(m\) is a monomial involving only \(x_1,x_2,x_4,x_5\), its value
can be taken outside the inner sum in its Fourier coefficient:

\begin{equation}
\label{eq:x1x2x3x4_outside}
\small
128\,\widehat f(m)
=\sum_{x_1,x_2,x_4,x_5\in\{-1,+1\}}
 m(x_1,x_2,x_4,x_5)
 \underbrace{\left(
 \sum_{x_3,x_6,x_7\in\{-1,+1\}}
 f(x_1,x_2,x_3,x_4,x_5,x_6,x_7)
 \right)}_{M[(x_1,x_2),(x_4,x_5)]}.
\end{equation}

Here \(\widehat f(m)\) denotes the coefficient indexed by \(m\).
For \(m=x_1x_2\), we have:
\[
\begin{aligned}
128\,\widehat f(2^{1-1}+2^{2-1})=W(3)
&=\sum_{x_1,x_2} x_1x_2\sum_{x_4,x_5}
M[(x_1,x_2),(x_4,x_5)].
\end{aligned}
\]
The inner sum gives the row totals $16,-4,-10,-30$ of $M$.
The corresponding weights $x_1x_2$ are $+1,-1,-1,+1$, so
$W(3)=16-(-4)-(-10)+(-30)=0.$

For monomials involving only $x_4,x_5$, the inner sum instead
runs over $x_1,x_2$, yielding the column totals of $M$.
For example, for \(m=x_4\), we have:
\[
\begin{aligned}
128\,\widehat f(2^{4-1})=W(8)
&=\sum_{x_4,x_5} x_4\sum_{x_1,x_2}
M[(x_1,x_2),(x_4,x_5)].
\end{aligned}
\]
The column totals are $18,-4,-10,-32$, with corresponding weights
$x_4$ of $+1,+1,-1,-1$. Hence $W(8)=18+(-4)-(-10)-(-32)=56$. With similar calculation, Table~\ref{tab:four_variable_fourier} is filled for each product of a row and column label, giving the scaled Fourier coefficients for all the monomials corresponding to  some product of  $x_1,x_2,x_4,x_5$. %
This table identifies the large coefficients used in Section~\ref{subsec:unate-basis-constraints}
and verifies that $x_1x_2$ and $x_4x_5$ lie outside the Fourier support.
\begin{table}[htbp]
\centering
\small
\begin{tabular}{c|rrrr}
\toprule
 & $1$ & $x_4$ & $x_5$ & $x_4x_5$\\
\midrule
$1$ & -28 & 56 & 44 & 0\\
$x_1$ & 52 & 16 & 12 & -24\\
$x_2$ & 40 & 12 & 16 & -12\\
$x_1x_2$ & 0 & -20 & -8 & -28\\
\bottomrule
\end{tabular}
\caption{Scaled Fourier coefficients $W(s)$ for the monomials in $x_1,x_2,x_4,x_5$, indexed by the product of the row and column monomials.}
\label{tab:four_variable_fourier}
\end{table}

\subsection{Pairing vertices along \(x_3,x_6,x_7\)}
\label{subsec:residual-data}

The scaled Fourier coefficient corresponding to
a monomial $\chi_s$ is
\[
\begin{aligned}
W(s)
&=\sum_{\mathbf{x}}\chi_s(\mathbf{x})f(\mathbf{x})\\
&=\sum_{\mathbf{x}:\,\chi_s(\mathbf{x})=+1}f(\mathbf{x})
-\sum_{\mathbf{x}:\,\chi_s(\mathbf{x})=-1}f(\mathbf{x}).
\end{aligned}
\]

For any $x_i$ appearing in $\chi_s$, the vertices can
be paired along the $x_i$-axis. Denote the two endpoints
of each pair by $\mathbf{x}$ and $\mathbf{x}^{(i)}$,
with $x_i=+1$ at $\mathbf{x}$.
Since $\chi_s=x_i\chi_{s+e_i}$, where $\chi_{s+e_i}$
is independent of $x_i$, we have
$\chi_s(\mathbf{x}^{(i)})=-\chi_s(\mathbf{x})$.
Hence
\[
W(s)=\sum_{\mathbf{x}:\,x_i=+1}
\chi_s(\mathbf{x})
\bigl[f(\mathbf{x})-f(\mathbf{x}^{(i)})\bigr].
\]
Thus, pairs on which $f$ does not change contribute
nothing to $W(s)$.

For $i\in\{3,6,7\}$, the variable $x_i$ appears in $p$
only as a linear term with a positive coefficient.
Therefore, $f=\sgn p$ is nondecreasing in $x_i$,
and the bracket above is $2$ where $f$ changes
and $0$ elsewhere. We examine the 64 vertices with $x_i=+1$ and construct $U_i$ from those for which flipping $x_i$ changes the value of $f$. For compactness we use integer encoding for the vertices:
For each let
\begin{equation}
U_i=\{u\in[0,127]\cap\mathbb{Z}: x_i(u)=+1,\ 
f(u)=+1,\ f(u\oplus 2^{i-1})=-1\}, \qquad i \in \{3,6,7\}
\end{equation}
where $x_i(u)$ denotes the $i$th coordinate of the vertex encoded by $u$. This definition gives the sets listed in Table~\ref{tab:Ui}. 
If the monomial $\chi_s$ contains $x_i$, it changes sign across each $x_i$-pair. Since $f$ is monotone along $x_i$,
only the pairs represented in $U_i$ contribute to $W(s)$,
with $f(u)-f(u\oplus 2^{i-1})=2$. Hence,
\begin{equation}
W(s)=2\sum_{u\in U_i}(-1)^{s\cdot u}.
\label{eq:pairs}
\end{equation}

\begin{table}[htbp]
\centering
\small
\begin{tabular}{c|l}
\toprule
$i$  & $U_i$\\
\midrule
3 & $3,9,10,17,50,74,81,82$\\
6 & $3,9,10,17,22,74,81,82$\\
7 & $3,9,22,50$\\
\bottomrule
\end{tabular}
\caption{Integer encodings of the vertices forming $U_i$, for $i\in\{3,6,7\}$.}
\label{tab:Ui}
\end{table}

\paragraph{Example: constructing $U_3$ at $C=1$.}
Consider row $+-$ and column $+-$ of the $C$ table,
so that $(x_1,x_2,x_4,x_5)=(+1,-1,+1,-1)$.
Here $p=5x_3+(1+5x_6+2x_7)$, where the expression
in parentheses takes the values $8,4,-2,-6$ over the
four assignments of $(x_6,x_7)$ in the order
$(++),(+-),(-+),(--)$.
Changing $x_3$ from $-1$ to $+1$ changes the sign of $p$
precisely when $|1+5x_6+2x_7|<5$.
This condition holds for the assignments $(+-)$ and $(-+)$.
Taking the endpoint with $x_3=+1$ in each pair gives
the integer encodings $2+16+64=82$ and $2+16+32=50$,
respectively. Thus this cell contributes $\{50,82\}$
to $U_3$. The other entries of the $C$ table, and the sets $U_6$ and $U_7$, are treated in the same way.

For the singleton mask \(s=k=2^{i-1}\), each summand
\((-1)^{k\cdot u}\) is the value of \(x_i\) at the endpoint
\(u\in U_i\). By construction that endpoint has \(x_i=+1\),
so \(W(k)=2|U_i|\). Accordingly, by counting the number of elements in $U_i$ from Table~\ref{tab:Ui}, the scaled Fourier coefficients of $x_3$, $x_6$, $x_7$ can be found as $W(4)=16$, $W(32)=16$ and $W(64)=8$, respectively. For any monomial  including $x_i$ (i.e., $\chi_s$ with $s_i=1$),
\eqref{eq:pairs} gives the bound \(\lvert W(s)\rvert\le 2|U_i|\).

Equality holds exactly when \(\chi_s\) is constant on \(U_i\),
so all terms in the sum have the same sign. To check for constancy, we can pick a reference vertex
$u_{\mathrm{ref}}\in U_i$ and require that $\chi_s$
evaluates to the same value at $u_{\mathrm{ref}}$ and
at every $u\in U_i$. This is equivalent to requiring
$s\cdot u=s\cdot u_{\mathrm{ref}}$ over $\F$, or
\[
s\cdot(u\oplus u_{\mathrm{ref}})=0,
\qquad u\in U_i.
\]

In our case, we can set $u_{\mathrm{ref}}=3$ for all
three sets $U_i$, since each contains $3$
(see Table~\ref{tab:Ui}).
For each $U_i$, we then solve these binary linear equations
for $s$ under the additional constraint that its
$i$th bit is set, ensuring that the corresponding monomial
contains $x_i$.

For example, for $i=7$, we have $U_7=\{3,9,22,50\}$,
giving the nonzero binary differences
$9\oplus3=10$, $22\oplus3=21$, and $50\oplus3=49$.
Letting $s_j$ denote the $j$th bit of $s$, we obtain
the equations
\[
\begin{aligned}
s_2+s_4 &= 0,\\
s_1+s_3+s_5 &= 0,\\
s_1+s_5+s_6 &= 0,
\end{aligned}
\]
over $\F$, subject to $s_7=1$.
Taking $s_1,s_2,s_5$ as free bits, we obtain
$s_4=s_2$ and $s_3=s_6=s_1+s_5$.
The $2^3=8$ assignments of the free bits yield
the eight masks listed for $i=7$ in
Table~\ref{tab:constant_on_Ui}.
The remaining entries are obtained analogously.

\begin{table}[htbp]
\centering
\footnotesize
\begin{tabular}{c|r|l|l}
\toprule
$i$ & $2|U_i|$ & Masks attaining the bound & Corresponding monomials\\
\midrule
3 & 16 & $4,31$ & $x_3,\ x_1x_2x_3x_4x_5$\\
6 & 16 & $32,59$ & $x_6,\ x_1x_2x_4x_5x_6$\\
7 & 8 & $64,74,81,91$ 
& $x_7,\ x_2x_4x_7,\ x_1x_5x_7,\ x_1x_2x_4x_5x_7$\\
  &   & $101,111,116,126$ 
& $x_1x_3x_6x_7,\ x_1x_2x_3x_4x_6x_7,\ 
x_3x_5x_6x_7,\ x_2x_3x_4x_5x_6x_7$\\
\bottomrule
\end{tabular}

\caption{Monomials containing $x_i$ that are constant on $U_i$,
together with their masks. These attain the upper bound
$2|U_i|$ on the scaled Fourier coefficient magnitude $|W(s)|$.}
\label{tab:constant_on_Ui}
\end{table}

\paragraph{Summary of the pairing analysis.}
Equation~\eqref{eq:pairs} determines the scaled Fourier
coefficients of all monomials containing $x_i$ from $U_i$.
Together, $U_3,U_6,U_7$ cover the $112$ monomials
containing at least one of $x_3,x_6,x_7$, while the
table of $M$ gives the remaining $16$ coefficients,
including the constant.

More importantly, Table~\ref{tab:constant_on_Ui}
provides the maximum scaled Fourier coefficient
magnitudes and the complete sets of monomials attaining
these maxima among monomials containing each of
$x_3,x_6,x_7$. These bounds and their equality cases
will be used to constrain the admissible monomial
bases in the subsequent lower-bound proofs.

\subsection{From sparse representations to monomial coordinates}

\subsubsection{Lifting the function and establishing monomial coordinates}
\label{subsec:rank-eight}

Recall that $f(\mathbf{x})=\sgn p(\mathbf{x})$ is the
seven-variable function from Section~\ref{sec:base}.
Introduce a new Boolean variable $t\in\{-1,+1\}$ and define
the eight-variable function
\[
F(t,\mathbf{x})=t f(\mathbf{x}),
\]
which we call the \emph{lift} of $f$.
The same operation applies to any strict sign representation
$r$ of $f$. Since $t^2=1$,
\[
F(t,\mathbf{x})\,t r(\mathbf{x})
=f(\mathbf{x})r(\mathbf{x})>0.
\]
Thus $tr$ strictly sign-represents $F$, with the same number
of monomials as $r$. The Fourier expansion of $F$ is simply
\[
F(t,\mathbf{x})=\sum_s \widehat f(s)t\chi_s(\mathbf{x}).
\]
In particular, the scaled Fourier coefficient of $t\chi_s$
in $F$ is $W(s)$.
The Fourier support of $F$ therefore includes the masks of
$t,tx_1,\ldots,tx_7$, which are linearly independent.

By Lemma~\ref{lem:contain}, the Fourier support of $F$
lies in the affine hull of the monomial masks of $tr$,
and hence in their linear span.
Consequently, the monomial masks of $tr$ span $\F^8$.
We can therefore select eight monomials of $tr$ whose
masks form a basis and use their values as new Boolean coordinates,
\[
y_j=t\chi_{s_j}(\mathbf{x}),\qquad j=1,\ldots,8.
\]
We call these the \emph{monomial coordinates}.
The change of variables is invertible because the eight
masks form a basis. Thus every assignment of the eight
new coordinates corresponds to exactly one assignment of
$(t,\mathbf{x})$.
In particular, if $r$ has exactly eight monomials,
then $tr$ is a linear form in these new coordinates.

\subsubsection{Using Fourier magnitudes to constrain the basis}
\label{subsec:unate-basis-constraints}

\begin{definition}[Unateness in a coordinate]
\label{def:unate}
Let \(H:\{-1,+1\}^n\to\{-1,+1\}\), and let
\(\mathbf y_{-j}\) denote the coordinates other than \(y_j\).
Define the discrete derivative in coordinate \(j\) by
\[
D_jH(\mathbf y_{-j})
=\frac{1}{2}(H(\mathbf y_{-j};+1)-H(\mathbf y_{-j};-1)),
\]
where \(H(\mathbf y_{-j};a)\) is the value of \(H\) with \(y_j=a\).
We say that \(H\) is \emph{unate in coordinate \(j\)} if
\(D_jH\) is everywhere nonnegative or everywhere nonpositive.
We say that \(H\) is \emph{unate} if this holds in every coordinate,
with the direction allowed to depend on \(j\).
\end{definition}

\begin{remark}
\label{rem:unate-derivative}
If \(H\) is unate in coordinate \(y_j\), then \(D_jH\) is either
everywhere nonnegative or everywhere nonpositive. Consequently,
\[
\E[|D_jH|]=|\E[D_jH]|.
\]
\end{remark}

\begin{lemma}[Discrete derivative identity]
\label{lem:derivative-identity}
Let \(H\) be a Boolean function and \(X\) be a monomial
in the coordinates other than \(y_j\). Then
\[
\E_{\mathbf y}[H y_j X]
=
\E_{\mathbf y_{-j}}[(D_jH)X].
\]
In particular, taking \(X=1\), we have
$\E_{\mathbf y}[H y_j]=\E_{\mathbf y_{-j}}[D_jH].$
\end{lemma}

\begin{proof}
For each fixed \(\mathbf y_{-j}\), averaging over
\(y_j=+1\) and \(y_j=-1\) gives
\[
\begin{aligned}
\E_{\mathbf y}[H y_j X]
&=\E_{\mathbf y_{-j}}\!\left[
\frac{1}{2}\left(H(\mathbf y_{-j};+1)-H(\mathbf y_{-j};-1)\right)
X(\mathbf y_{-j})
\right]\\
&=\E_{\mathbf y_{-j}}[(D_jH)X].
\end{aligned}
\]
\end{proof}

\begin{lemma}[Unate basis extraction]
\label{lem:unate-basis}
Let \(R\) be a strict sign representation of a Boolean
function \(H\), and suppose that the monomial masks of \(R\)
span a \(k\)-dimensional space over \(\mathbb F_2\).
If \(R\) contains at most \(k+1\) monomials, then a basis
can be selected from these monomials such that \(H\),
expressed in the corresponding monomial coordinates,
is unate.
\end{lemma}

\begin{proof}
If \(R\) contains exactly \(k\) monomials, their masks
form a basis. In the corresponding monomial coordinates,
\(R\) is a linear form, whose sign is unate.

Otherwise, \(R\) contains \(k+1\) monomials, and their
masks have a unique nonzero binary linear dependence.
Among the monomials participating in this dependence,
choose one whose coefficient has the smallest absolute
value. Removing this monomial leaves a basis, and the
removed monomial is the product of the other monomials
in the dependence.

Using the remaining monomials as coordinates
\(y_1,\ldots,y_k\), we obtain independent uniform sign coordinates:
linear independence of their masks ensures that every assignment
in \(\{-1,+1\}^k\) is attained equally often. We can therefore write
\[
R(\mathbf y)
=\sum_{j=1}^{k}\alpha_j y_j
+\beta\prod_{j\in I}y_j,
\]
where \(I\subseteq\{1,\ldots,k\}\) and $|\beta|\leq|\alpha_j|,\qquad j\in I$.
In particular, for every fixed \(j\in I\), we can write
\[
R(\mathbf y)
=
y_j\left(
\alpha_j+\beta
\prod_{\ell\in I\setminus\{j\}}y_\ell
\right)
+\sum_{\ell\ne j}\alpha_\ell y_\ell.
\]
Since \(|\beta|\leq|\alpha_j|\), the coefficient of
\(y_j\) is always nonnegative if \(\alpha_j>0\)
and nonpositive if \(\alpha_j<0\), regardless of
the values of the other coordinates. When \(j\notin I\), the coefficient of \(y_j\) is simply \(\alpha_j\). Thus, \(R\) is monotone in each coordinate, with a
possibly different direction for each coordinate.
Consequently, \(H=\sgn R\) is unate in the selected
monomial coordinates.
\end{proof}

The following Fourier magnitude bound follows from unateness and the discrete derivative identity
(cf.~\cite{GotsmanLinial1994}).
\begin{lemma}[Fourier magnitude dominance under unateness]
\label{lem:unate-fourier}
Let \(H\) be a Boolean function that is unate in
coordinate \(y_j\), and let \(X\) be any monomial
in the coordinates other than \(y_j\). Then
\[
\bigl|\E_{\mathbf y}[H y_j X]\bigr|
\leq
\bigl|\E_{\mathbf y}[H y_j]\bigr|.
\]
Equivalently, the Fourier coefficient of \(y_j\)
has magnitude at least as large as that of every
monomial containing \(y_j\).
\end{lemma}

\begin{proof}
We have
\[
\begin{aligned}
\bigl|\E_{\mathbf y}[H y_j X]\bigr|
&=\bigl|\E_{\mathbf y_{-j}}[(D_jH)X]\bigr|
&&\text{(Lemma~\ref{lem:derivative-identity})}\\
&\leq \E_{\mathbf y_{-j}}[|(D_jH)X|]
&&\text{(triangle inequality)}\\
&=\E_{\mathbf y_{-j}}[|D_jH|]
&&\text{(since \(|X|=1\))}\\
&=\bigl|\E_{\mathbf y_{-j}}[D_jH]\bigr|
&&\text{(Remark~\ref{rem:unate-derivative})}\\
&=\bigl|\E_{\mathbf y}[H y_j]\bigr|
&&\text{(Lemma~\ref{lem:derivative-identity}, with $X=1$).}
\end{aligned}
\]

\end{proof}

Let \(y_1,\ldots,y_8\) be the new sign coordinates
given by a basis of lifted monomials. Suppose that
\(F\), expressed in these coordinates, is unate in
each \(y_j\). Since the coordinate transformation is bijective,
it preserves the uniform measure on the cube. Every Fourier monomial has a unique expression as a product of the \(y_j\)'s, and its Fourier
coefficient is unchanged under this relabeling.

By Lemma~\ref{lem:unate-fourier}, if a Fourier
monomial has a coefficient of magnitude at least
$\lambda>0$, then the Fourier coefficient of every
basis coordinate $y_j$ appearing in its product
expression must also have magnitude at least $\lambda$.

\begin{corollary}[Spectral threshold characterization
of a unate basis]
\label{cor:unate-basis-threshold}
Let \(\mathcal{B}=\{y_1,\ldots,y_k\}\) be a monomial basis
with linearly independent masks. Suppose that the Boolean
function \(H\) depends only on these coordinates and is
unate in each of them. Under the uniform measure on the
original cube, the \(y_j\)'s are independent and uniformly
distributed signs.

For a threshold $\lambda>0$, let the \emph{threshold set}
$\mathcal{S}_\lambda$ consist of all monomials whose
Fourier coefficients have magnitude at least $\lambda$,
and define
\[
\mathcal{B}_\lambda
=\mathcal{B}\cap\mathcal{S}_\lambda.
\]
Then, taking spans over the corresponding binary masks,
\[
\operatorname{span}_{\mathbb F_2}(\mathcal{B}_\lambda)
=
\operatorname{span}_{\mathbb F_2}(\mathcal{S}_\lambda).
\]
In particular,
\[
|\mathcal{B}_\lambda|
=
\dim\operatorname{span}_{\mathbb F_2}
(\mathcal{S}_\lambda).
\]
\end{corollary}

\begin{proof}
Since \(H\) depends only on the coordinates in \(\mathcal{B}\),
every monomial in its Fourier support is uniquely expressible
as a product of basis monomials.
By Lemma~\ref{lem:unate-fourier}, every basis monomial
in the product expression of a monomial in
\(\mathcal{S}_\lambda\) must belong to
\(\mathcal{B}_\lambda\).

Since products of monomials correspond to sums of their
binary masks, we obtain
\[
\operatorname{span}_{\mathbb F_2}(\mathcal{S}_\lambda)
\subseteq
\operatorname{span}_{\mathbb F_2}(\mathcal{B}_\lambda).
\]
The reverse inclusion follows from
\(\mathcal{B}_\lambda\subseteq\mathcal{S}_\lambda\).

Since the masks of the basis monomials are linearly
independent, the dimension of the common span is
\(|\mathcal{B}_\lambda|\).
\end{proof}

This corollary allows us to constrain the composition of
a unate monomial basis without explicitly constructing it.
For example, if the Fourier monomials with coefficient
magnitudes at least $\lambda$ span an $M$-dimensional mask
space, then any unate monomial basis must contain exactly
$M$ monomials from this threshold set.

We now apply this observation to the lifted function $F$.
Using the scaled Fourier coefficients $W(s)$, we consider
successively lower thresholds and determine how the
dimension of the span of the threshold set increases.
At each threshold, the corollary determines exactly how
many monomials from the threshold set must belong to
the basis.

\begin{itemize}
    \item At the scaled thresholds \(56,52,44,40\), the lifted
    monomials \(tx_4,tx_1,tx_5,tx_2\) enter the threshold
    set in that order. Each contains an original variable
    absent from the other three, so they are linearly
    independent, and the span dimensions at these
    thresholds are \(1,2,3,4\), respectively.
    By Corollary~\ref{cor:unate-basis-threshold},
    all four monomials must belong to any monomial basis
    in whose coordinates \(F\) is unate.

    \item At threshold \(28\), two additional monomials enter
    the threshold set: \(t\) and \(tx_1x_2x_4x_5\).
    Both lie outside the span of the four forced monomials,
    since neither can be obtained as a product of a subset
    of \(tx_4,tx_1,tx_5,tx_2\).
    Moreover,
    \[
    (tx_4)(tx_1)(tx_5)(tx_2)=x_1x_2x_4x_5,
    \]
    so multiplying either of the two additional monomials
    by this product gives the other.
    Thus either one extends the existing span to the
    same five-dimensional space. By Corollary~\ref{cor:unate-basis-threshold}, the
    basis must contain five monomials from this threshold
    set. Since four are already forced, it must contain
    exactly one of \(t\) and \(tx_1x_2x_4x_5\).
\item At threshold \(16\), the only lifted monomials
    involving any of \(x_3,x_6,x_7\) are $tx_3$, $tx_1x_2x_3x_4x_5$, $tx_6$, $tx_1x_2x_4x_5x_6$, 
    as follows from Table~\ref{tab:constant_on_Ui}.
    The first two differ by the factor \(x_1x_2x_4x_5\),
    which is already in the span of the first five
    basis monomials. The same holds for the last two.
    Thus the first pair introduces the \(x_3\) direction
    and the second pair introduces the \(x_6\) direction.
    These two directions are independent, increasing
    the span dimension from five to seven.
    By Corollary~\ref{cor:unate-basis-threshold},
    the basis must contain exactly one monomial
    from each pair. %

\item At threshold \(8\), the remaining \(x_7\) direction
is introduced by eight lifted monomials containing \(x_7\),
corresponding to the masks: $64,74,81,91,101,111,116,126$
in the last row of Table~\ref{tab:constant_on_Ui}.
Any one of these extends the existing seven-dimensional
span to dimension eight.
Hence the basis must contain exactly one of these
eight lifted monomials.
\end{itemize}

In summary, any monomial basis in whose coordinates
\(F\) is unate must consist of eight monomials
selected according to the following constraints:
\begin{equation}
\boxed{
\begin{aligned}
&tx_1,\quad tx_2,\quad tx_4,\quad tx_5,\\
&t \quad \text{or} \quad tx_1x_2x_4x_5,\\
&tx_3 \quad \text{or} \quad tx_1x_2x_3x_4x_5,\\
&tx_6 \quad \text{or} \quad tx_1x_2x_4x_5x_6,\\
&t\chi_e,\quad
e\in\{64,74,81,91,101,111,116,126\}.
\end{aligned}
}
\label{eq:unate_basis_characterization}
\end{equation}

By Lemma~\ref{lem:unate-basis}, any strict sign representation $r$ of $f$ with at most nine monomials must, upon lifting, contain an eight-monomial basis selected according to  \eqref{eq:unate_basis_characterization}. This necessary condition will be used in both the unrestricted and Fourier-restricted
lower-bound proofs.

\subsection{Proof of $d(f)=9$}
\label{sec:unrestricted_lower_bound}
We prove that \(f\) has no strict sign representation with exactly
eight monomials. Suppose, for contradiction, that \(r\) is such a
representation. After lifting, the eight monomials of \(tr\) give
an independent system of sign coordinates, in which \(tr\) is a
linear form. We will show that two comparisons of conditional
means of \(F\) require opposite orderings of the same two linear
scores.

\paragraph{Step 1. Convert a putative eight-term representation
to a linear form.}
By Section~\ref{subsec:rank-eight}, the masks of the lifted
monomials span an eight-dimensional space. Suppose the
representation has exactly eight terms. Its lifted monomials
then form a basis, and their values $y_1,\ldots,y_8$ serve
as the monomial coordinates.
In these coordinates, the lifted polynomial $tr$ is a
linear form. Therefore, $F=\sgn(tr)$ is unate in each
coordinate. Consequently, by
\eqref{eq:unate_basis_characterization}, the four forced
monomials and one of the two admissible fifth monomials
must belong to this basis.

\paragraph{Step 2. Condition on the first five monomial coordinates.}
Write $y_i=tx_i$ for $i\in\{1,2,4,5\}$, and let $y_0$
be the fifth basis monomial.
Fix these five coordinates and define their contribution
to the linear form, which we call their \emph{score}, as
\begin{equation}
\label{eq:z-score}
   z=a_0y_0+a_1y_1+a_2y_2+a_4y_4+a_5y_5,
\end{equation}
where $a_i$ denotes the coefficient of $y_i$ in $tr$.
Let $U$ be the contribution of the remaining three coordinates.The total score is then $z+U$, and the output is $F=\sgn(z+U)$.

The remaining three coordinates are independent of the
five fixed coordinates. Hence, regardless of how the
five coordinates are fixed, $U$ takes the same eight
values with equal probability.
Denote these values by $u_1,\ldots,u_8$.

For a given score $z$, the average value of $F$
over the remaining eight assignments is
\[
G(z)=\frac{1}{8}\sum_{\ell=1}^{8}\sgn(z+u_\ell).
\]
Since the sign function is nondecreasing, so is $G(z)$.

\paragraph{Step 3. Compare two assignments at each value of \(y_0\).}
In the order $(y_1,y_2,y_4,y_5)$, take
\[
A=(1,-1,-1,1),\qquad B=(1,1,-1,-1).
\]
We compare $A$ with $B$ twice, once at each value of the fifth monomial, $y_0$.
For either choice of the fifth monomial, both assignments
$A$ and $B$ are compatible with either value of $y_0$.
Indeed, both assignments satisfy $y_1y_2y_4y_5=+1$, so $x_1x_2x_4x_5=t^4y_1y_2y_4y_5=+1$.
Consequently, whether the fifth monomial is $t$ or
$tx_1x_2x_4x_5$, its assigned value $y_0$ determines
the original coordinates by
\[
t=y_0,\qquad
x_i=y_0y_i,\quad i\in\{1,2,4,5\}.
\]

Hence, fixing the five monomial coordinates fixes precisely
$t,x_1,x_2,x_4,x_5$. By bijectivity of the coordinate
transformation, averaging over the remaining three monomial
coordinates is equivalent to averaging over $x_3,x_6,x_7$
in the original coordinate system. The conditional mean
of $F=tf$ is therefore the corresponding entry of $tM/8$,
with $M$ given in Table~\ref{tab:CM}.

Let $z_A(y_0)$ and $z_B(y_0)$ be the linear scores
given by \eqref{eq:z-score} for assignments $A$ and $B$.
For either value of $y_0$,
\begin{equation}
\label{eq:z_difference}
z_A(y_0)-z_B(y_0)=2(a_5-a_2).
\end{equation}

We now compute $G(z_A(y_0))$ and $G(z_B(y_0))$.
Recall that the rows and columns of $M$ are indexed by
the sign patterns of $(x_1,x_2)$ and $(x_4,x_5)$,
respectively.

\begin{itemize}
    \item For $y_0=+1$, we have $t=+1$ and $x_i=y_i$.
    Thus,
    \[
    G(z_A(+1))=M(+-,-+)/8=-4/8,
    \]
    \[
    G(z_B(+1))=M(++,--)/8=-8/8.
    \]
    Since $G$ is nondecreasing, $z_A(+1)>z_B(+1)$.
    By \eqref{eq:z_difference}, we obtain
    \[
    2(a_5-a_2)>0.
    \]

    \item For $y_0=-1$, we have $t=-1$ and $x_i=-y_i$
    for the four fixed original coordinates.
    Moreover, $F=-f$. Thus,
    \[
    G(z_A(-1))=-M(-+,+-)/8=4/8,
    \]
    \[
    G(z_B(-1))=-M(--,++)/8=6/8.
    \]
    Since $G$ is nondecreasing, $z_A(-1)<z_B(-1)$.
    By \eqref{eq:z_difference}, we obtain
    \[
    2(a_5-a_2)<0.
    \]
\end{itemize}

This is a contradiction, since $2(a_5-a_2)$ cannot be
both positive and negative. The contradiction arose from assuming that $f$ has an
eight-term strict sign representation.
Section~\ref{subsec:rank-eight} already rules out fewer than eight terms, and $p$ gives a nine-term strict sign representation. Therefore $d(f)=9$.

\subsection{Proof of $d_{\mathrm{in}}(f)=10$}
\label{sec:restricted_lower_bound}
Direct evaluation on the 128 vertices of the Boolean cube
gives $f(\mathbf{x})q(\mathbf{x})\geq 2$.
Thus $q$ strictly sign-represents $f$.
All ten monomials of $q$ belong to the Fourier support
of $f$, as established by the preceding Fourier coefficient
calculations. Hence $d_{\mathrm{in}}(f)\leq 10$. Thus, to complete the proof we need to show that $d_{\mathrm{in}}(f)\geq 10$, which we establish in four steps:
\paragraph{Step 1. Extract a unate basis from a nine-term support.}
Since $d(f)=9$ by Section~\ref{sec:unrestricted_lower_bound}, it
suffices to rule out Fourier-supported sign representations with
exactly nine monomials. Suppose, for contradiction, that $r$ is a
strict sign representation of $f$ with nine monomials, all belonging
to the Fourier support of $f$.

By Section~\ref{subsec:rank-eight}, the monomial masks
of the lifted representation \(tr\) span an
eight-dimensional space.
By Lemma~\ref{lem:unate-basis}, eight of these monomials
can be selected as a basis in whose coordinates
\(F=\sgn(tr)\) is unate. We now use Corollary~\ref{cor:unate-basis-threshold}
to constrain the possible choices of this basis.

\paragraph{Step 2. Specify the candidate bases.}
By the characterization in \eqref{eq:unate_basis_characterization},
the selected monomial basis must be one of the 64 alternatives.
Suppressing the common lift
factor \(t\), we express the basis in terms of
integer masks as
\begin{equation}
 B=\{1,2,8,16,c,a,b,e\},\qquad
 \begin{aligned}
 c&\in\{0,27\},\\
 a&\in\{4,31\},\\
 b&\in\{32,59\},\\
 e&\in\{64,74,81,91,101,111,116,126\}.
 \end{aligned}
 \label{eq:base_masks}
\end{equation}

Let \(s\) denote the mask of the remaining ninth
monomial. We will show that, for every candidate
basis, this monomial must lie outside the Fourier
support of \(f\).

\paragraph{Step 3. Four-vertex cancellation.}
Suppose that we can find two positive vertices \(u,v\)
and two negative vertices \(w,z\) of \(f\).
Since \(r\) is a strict sign representation of \(f\),
we have
\[
r(u)>0,\qquad r(v)>0,\qquad
r(w)<0,\qquad r(z)<0.
\]
Consequently,
\begin{equation}
r(u)+r(v)-r(w)-r(z)>0.
\label{eq:trade}
\end{equation}
Our aim is now to choose four such vertices so that
the individual contribution of each of the eight basis
monomials to the sum on the left-hand side of
\eqref{eq:trade} is zero, leaving only
the contribution of the ninth monomial.
Since the inequality must still hold, such a choice
of vertices imposes a necessary condition on the
ninth monomial.

Now, observe that cancellation of a basis monomial requires
\[
\chi_s(u)+\chi_s(v)=\chi_s(w)+\chi_s(z).
\]
Since monomial values are bipolar, equality of these sums
implies equality of the corresponding products, and hence
$(-1)^{s\cdot(u\oplus v\oplus w\oplus z)}=1$ for all $s\in B$.
As the masks in $B$ span $\F^7$, simultaneous cancellation
of all eight basis monomials requires
\begin{equation}
\label{eq:xor_constraint}
   u\oplus v\oplus w\oplus z=0, \qquad \text{equivalently} \qquad v=u\oplus w\oplus z.
\end{equation}
Further, setting \(\delta=u\oplus w\) and \(\eta=u\oplus z\), we obtain another equivalent expression:
\[
\boxed{v=u\oplus\delta\oplus\eta} \qquad
\text{since} \qquad w=u\oplus\delta,\qquad z=u\oplus\eta.
\]

Consider an individual term $a_h\chi_h(\mathbf{x})$
of the polynomial $r(\mathbf{x})$, where $h$
is its monomial mask and $a_h$ its coefficient.
Define
\[
\Delta_h=\chi_h(u)+\chi_h(v)-\chi_h(w)-\chi_h(z),
\]
so that the contribution of this monomial to the
left-hand side of \eqref{eq:trade} is $a_h\Delta_h$.
Using the expressions for $v,w,z$ in terms of
$u,\delta,\eta$, we obtain
\begin{equation}
\begin{aligned}
\Delta_h
&=\chi_h(u)\left(
  1+(-1)^{h\cdot(\delta\oplus\eta)}
  -(-1)^{h\cdot\delta}-(-1)^{h\cdot\eta}
  \right)\\
&=\chi_h(u)
  \bigl(1-(-1)^{h\cdot\delta}\bigr)
  \bigl(1-(-1)^{h\cdot\eta}\bigr),
\end{aligned}
\label{eq:factor}
\end{equation}
where all inner products are taken over $\mathbb F_2$.
Thus,
\begin{equation}
\label{eq:nonzero_contribution}
\Delta_h\neq 0
\quad\Longleftrightarrow\quad
h\cdot\delta=h\cdot\eta=1.
\end{equation}
To find four-vertex configurations that cancel the contributions of the eight basis monomials, we could examine all $\tbinom{50}{2}\tbinom{78}{2}=3,678,675$ quadruples, since $f$ has 50 positive and 78 negative vertices.
Although this exhaustive search is readily feasible by
computer, our aim is to obtain a hand-verifiable proof
using a small collection of explicit quadruples.
There is, however, no guarantee that sufficient constraints
on the ninth monomial can be obtained even by examining
all possible quadruples.

For our function $f$, however, the seven quadruples in
Table~\ref{tab:quadruples_ps_AD} suffice to constrain the
ninth monomial for all 64 candidate bases, as shown below. Note that the values of $q$ verify that each quadruple consists of two positive and two negative vertices of $f$. Since $\sgn(q)=f=\sgn(r)$, \eqref{eq:trade} holds for
the putative strict sign representation $r$ and
binary representation ascertains $u\oplus v\oplus w\oplus z=0$ for all rows.

\begin{table}[htbp]
\centering
\footnotesize
\setlength{\tabcolsep}{3pt}
\begin{tabular}{c|llll|cccc|rr}
\toprule
 & $u$ & $v$ & $w$ & $z$
 & $q(u)$ & $q(v)$ & $q(w)$ & $q(z)$
 & $\delta$ & $\eta$ \\
\midrule
$\mathrm{Quad}_1$
& $\mathtt{0001010}$ (10) & $\mathtt{1010001}$ (81)
& $\mathtt{0011000}$ (24) & $\mathtt{1000011}$ (67)
& 6 & 2 & -2 & -2 & 18 & 73 \\

$\mathrm{Quad}_2$
& $\mathtt{0001001}$ (9)  & $\mathtt{0010110}$ (22)
& $\mathtt{1000111}$ (71) & $\mathtt{1011000}$ (88)
& 2 & 2 & -6 & -6 & 78 & 81 \\

$\mathrm{Quad}_3$
& $\mathtt{0001001}$ (9) & $\mathtt{0010110}$ (22)
& $\mathtt{0000111}$ (7) & $\mathtt{0011000}$ (24)
& 2 & 2 & -2 & -2 & 14 & 17 \\

$\mathrm{Quad}_4$
& $\mathtt{1001010}$ (74) & $\mathtt{1010001}$ (81)
& $\mathtt{1000011}$ (67) & $\mathtt{1011000}$ (88)
& 2 & 2 & -2 & -6 & 9 & 18 \\

$\mathrm{Quad}_5$
& $\mathtt{0001001}$ (9)  & $\mathtt{0110010}$ (50)
& $\mathtt{0011000}$ (24) & $\mathtt{0100011}$ (35)
& 2 & 2 & -2 & -14 & 17 & 42 \\

$\mathrm{Quad}_6$
& $\mathtt{0001001}$ (9)  & $\mathtt{0110010}$ (50)
& $\mathtt{1011000}$ (88) & $\mathtt{1100011}$ (99)
& 2 & 2 & -6 & -18 & 81 & 106 \\

$\mathrm{Quad}_7$
& $\mathtt{0010001}$ (17) & $\mathtt{1001010}$ (74)
& $\mathtt{0011000}$ (24) & $\mathtt{1000011}$ (67)
& 6 & 2 & -2 & -2 & 9 & 82 \\
\bottomrule
\end{tabular}
\caption{Selected quadruples of vertices, their values under
the Fourier-supported sign representation $q$, and the
corresponding difference masks $\delta$ and $\eta$.
Vertices are given in binary with their decimal
encodings in parentheses.}
\label{tab:quadruples_ps_AD}
\end{table}

\begin{table}[htbp]
\centering
\footnotesize
\resizebox{\linewidth}{!}{%
\begin{tabular}{c|cccccccccc}
\toprule
 \multicolumn{1}{c}{}
 & 0 & 1 & 2 & 4 & 8 & 16 & 27 & 31 & 32 & 59\\
 \multicolumn{1}{c}{}
 & $1$
 & $x_1$
 & $x_2$
 & $x_3$
 & $x_4$
 & $x_5$
 & {\scriptsize $x_1x_2x_4x_5$}
 & {\scriptsize $x_1x_2x_3x_4x_5$}
 & $x_6$
 & {\scriptsize $x_1x_2x_4x_5x_6$}\\
\midrule
Quad$_1$ & (0,0)&(0,1)&(1,0)&(0,0)&(0,1)&(1,0)&(0,0)&(0,0)&(0,0)&(0,0)\\
Quad$_2$ & (0,0)&(0,1)&(1,0)&(1,0)&(1,0)&(0,1)&(0,0)&(1,0)&(0,0)&(0,0)\\
Quad$_3$ & (0,0)&(0,1)&(1,0)&(1,0)&(1,0)&(0,1)&(0,0)&(1,0)&(0,0)&(0,0)\\
Quad$_4$ & (0,0)&(1,0)&(0,1)&(0,0)&(1,0)&(0,1)&(0,0)&(0,0)&(0,0)&(0,0)\\
Quad$_5$ & (0,0)&(1,0)&(0,1)&(0,0)&(0,1)&(1,0)&(0,0)&(0,0)&(0,1)&(0,1)\\
Quad$_6$ & (0,0)&(1,0)&(0,1)&(0,0)&(0,1)&(1,0)&(0,0)&(0,0)&(0,1)&(0,1)\\
Quad$_7$ & (0,0)&(1,0)&(0,1)&(0,0)&(1,0)&(0,1)&(0,0)&(0,0)&(0,0)&(0,0)\\
\bottomrule
\end{tabular}%
}
\caption{The pairs $(h\cdot\delta,h\cdot\eta)$ for
all possible masks of the first seven basis monomials
and the seven selected quadruples.
The absence of $(1,1)$ entries confirms that these
basis monomials cancel in every quadruple.}
\label{tab:cancellation_first_seven}
\end{table}
Recall that the putative nine-term representation $r$
consists of one of the 64 candidate eight-monomial bases
in \eqref{eq:base_masks} and an additional monomial with
mask $s$, yet to be determined.
To constrain $s$ without treating the 64 candidate bases
individually, we first consider the ten possible masks from which
the first seven basis monomials must be selected:
\[
h\in\{0,1,2,4,8,16,27,31,32,59\}.
\]

For each of the seven quadruples and every mask
\(h\) in this set, at least one of the two inner
products \(h\cdot\delta\) and \(h\cdot\eta\) is zero,
as shown in Table~\ref{tab:cancellation_first_seven}.
Hence, the first seven basis monomials cancel in every
quadruple, regardless of which of their alternatives are selected.

It therefore suffices to check the cancellation
condition for the eighth basis mask \(e\).
Table~\ref{tab:cancellation_eighth} gives the pairs
\((e\cdot\delta,e\cdot\eta)\) for all eight possible
choices of \(e\), which are listed in \eqref{eq:base_masks}. We see that every entry other than
\((1,1)\) indicates a quadruple for which all eight
basis monomials cancel.

\begin{table}[htbp]
\centering
\scriptsize
\resizebox{\linewidth}{!}{%
\begin{tabular}{c|cccccccc}
\toprule
\multicolumn{1}{c}{}
 & 64 & 74 & 81 & 91 & 101 & 111 & 116 & 126\\
\multicolumn{1}{c}{}
 & $x_7$
 & $x_2x_4x_7$
 & $x_1x_5x_7$
 & $x_1x_2x_4x_5x_7$
 & $x_1x_3x_6x_7$
 & $x_1x_2x_3x_4x_6x_7$
 & $x_3x_5x_6x_7$
 & $x_2x_3x_4x_5x_6x_7$\\
\midrule
Quad$_1$ & (0,1)&(1,0)&(1,0)&(0,1)&(0,0)&\textbf{(1,1)}&\textbf{(1,1)}&(0,0)\\
Quad$_2$ & \textbf{(1,1)}&\textbf{(1,1)}&\textbf{(1,1)}&\textbf{(1,1)}&(0,0)&(0,0)&(0,0)&(0,0)\\
Quad$_3$ & (0,0)&(0,0)&(0,0)&(0,0)&\textbf{(1,1)}&\textbf{(1,1)}&\textbf{(1,1)}&\textbf{(1,1)}\\
Quad$_4$ & (0,0)&\textbf{(1,1)}&\textbf{(1,1)}&(0,0)&(1,0)&(0,1)&(0,1)&(1,0)\\
Quad$_5$ & (0,0)&(0,0)&(0,0)&(0,0)&\textbf{(1,1)}&\textbf{(1,1)}&\textbf{(1,1)}&\textbf{(1,1)}\\
Quad$_6$ & \textbf{(1,1)}&\textbf{(1,1)}&\textbf{(1,1)}&\textbf{(1,1)}&(0,0)&(0,0)&(0,0)&(0,0)\\
Quad$_7$ & (0,1)&(1,0)&(1,0)&(0,1)&\textbf{(1,1)}&(0,0)&(0,0)&\textbf{(1,1)}\\
\bottomrule
\end{tabular}%
}
\caption{The pairs $(e\cdot\delta,e\cdot\eta)$ for
all eight possible choices of the eighth basis
monomial.
Bold entries indicate quadruples for which this
monomial does not cancel.}
\label{tab:cancellation_eighth}
\end{table}
For each possible choice of \(e\), define its set of cancellation
quadruples by
\[
R_e=\{i:(e\cdot\delta_i)(e\cdot\eta_i)=0\},
\]
where \(i\) indexes the quadruples in Table~\ref{tab:quadruples_ps_AD}
and \(\delta_i,\eta_i\) are their corresponding masks. These sets can be
read directly from Table~\ref{tab:cancellation_eighth}.
To treat several choices of \(e\) simultaneously, we take the
intersection of their cancellation sets. For example,
\[
R_{64}\cap R_{74}\cap R_{81}\cap R_{91}
=\{1,3,5,7\}.
\]

Table~\ref{tab:quad_groups} partitions the eight possible
choices of $e$ into three groups and lists the common
cancellation quadruples for each group.
Since the first seven basis monomials cancel in all
seven quadruples, all eight basis monomials cancel in
the quadruples listed for each group.

Recall that to rule out a putative representation $r$,
it suffices to find a single quadruple for which all nine
monomials cancel, contradicting \eqref{eq:trade}.
Thus, for each candidate basis, the ninth monomial must have a nonzero contribution in every quadruple that cancels the eight basis monomials.

\begin{table}[htbp]
\centering
\small
\begin{tabular}{c|c}
\toprule
Choices of eighth basis mask & Common cancellation quadruples\\
$e$ & Quad$_i$\\
\midrule
64, 74, 81, 91 & 1, 3, 5, 7\\
101, 126       & 1, 2, 4, 6\\
111, 116       & 2, 4, 6, 7\\
\bottomrule
\end{tabular}
\caption{Grouping of the possible eighth basis masks
$e$ according to the quadruples for which the contribution
of the eighth basis monomial to \eqref{eq:trade} vanishes
for every $e$ in the group.
Thus, all eight basis monomials cancel in the
quadruples listed for each group.}
\label{tab:quad_groups}
\end{table}

\paragraph{Step 4. Solve the equations for the ninth mask.}

For each group in Table~\ref{tab:quad_groups}, all eight
basis monomials cancel in the listed quadruples.
Since $r$ is assumed to strictly sign-represent $f$,
the left-hand side of \eqref{eq:trade} must be positive.
Hence, the contribution of the ninth monomial must
itself be positive.
Its mask $s$ must therefore satisfy
$s\cdot\delta=s\cdot\eta=1$ for each of these quadruples.

Let \(s_i\) denote the \(i\)-th bit of the ninth mask \(s\).
For each group in Table~\ref{tab:quad_groups}, we solve the
system of equations arising from the corresponding
quadruples over \(\mathbb{F}_2\).
In the binary mask notation used below, the bits are ordered from
coordinate $7$ (leftmost) to coordinate $1$ (rightmost).

\paragraph{Quadruples 1, 3, 5, and 7.}
The corresponding pairs
\((\delta,\eta)\) in Table~\ref{tab:quadruples_ps_AD} are
\[
(18,73),\quad (14,17),\quad (17,42),\quad (9,82).
\]
Since \(s\cdot\delta=s\cdot\eta=1\) must hold for each
quadruple, we obtain seven distinct equations over
\(\mathbb{F}_2\):

\begin{table}[htbp]
\centering
\footnotesize
\begin{tabular}{c|c|c}
\toprule
Equation & Binary mask form & Decimal mask ($\delta$ or $\eta$)\\
\midrule
$s_1+s_4=1$     & $\mathtt{0001001} \cdot s=1$ & 9  \\
$s_2+s_3+s_4=1$ & $\mathtt{0001110}\cdot s=1$ & 14 \\
$s_1+s_5=1$     & $\mathtt{0010001}\cdot s=1$ & 17 \\
$s_2+s_5=1$     & $\mathtt{0010010}\cdot s=1$ & 18 \\
$s_2+s_4+s_6=1$ & $\mathtt{0101010}\cdot s=1$ & 42 \\
$s_1+s_4+s_7=1$ & $\mathtt{1001001}\cdot s=1$ & 73 \\
$s_2+s_5+s_7=1$ & $\mathtt{1010010}\cdot s=1$ & 82 \\
\bottomrule
\end{tabular}
\caption{Equations obtained from quadruples $1,3,5,7$ over $\mathbb{F}_2$.}
\label{tab:equations_group1}
\end{table}

From the equations associated with masks 9, 17, and 18 we get
$s_4=s_5=1+s_1,\qquad s_2=s_1$.
Consequently, \(s_2+s_4=1\).
Substituting these relations into the equations associated with masks
\(14,42,73\) gives $s_3=s_6=s_7=0$. The remaining equation, associated
with mask 82, is automatically satisfied. Hence, the solution set is
given by
\[
s=(s_1,s_1,0,1+s_1,1+s_1,0,0),
\]
where $s_1\in\{0,1\}$. In decimal notation, the solution set is $\{3,24\}$.

\paragraph{Quadruples 1, 2, 4, and 6.}
The corresponding pairs
\((\delta,\eta)\) in Table~\ref{tab:quadruples_ps_AD} are
\[
(18,73),\quad (78,81),\quad (9,18),\quad (81,106).
\]
Since \(s\cdot\delta=s\cdot\eta=1\) must hold for each
quadruple, we obtain six distinct equations over
\(\mathbb{F}_2\):

\begin{table}[htbp]
\centering
\footnotesize
\begin{tabular}{c|c|c}
\toprule
Equation & Binary mask form & Decimal mask ($\delta$ or $\eta$)\\
\midrule
$s_1+s_4=1$         & $\mathtt{0001001}\cdot s=1$ & 9   \\
$s_2+s_5=1$         & $\mathtt{0010010}\cdot s=1$ & 18  \\
$s_1+s_4+s_7=1$     & $\mathtt{1001001}\cdot s=1$ & 73  \\
$s_2+s_3+s_4+s_7=1$ & $\mathtt{1001110}\cdot s=1$ & 78  \\
$s_1+s_5+s_7=1$     & $\mathtt{1010001}\cdot s=1$ & 81  \\
$s_2+s_4+s_6+s_7=1$ & $\mathtt{1101010}\cdot s=1$ & 106 \\
\bottomrule
\end{tabular}
\caption{Equations obtained from quadruples $1,2,4,6$
over $\mathbb{F}_2$.}
\label{tab:equations_group2}
\end{table}

From the equations associated with masks 9 and 18 we get
$s_1+s_4=s_2+s_5=1$.
Substituting the first equality into the equation
associated with mask 73 gives $s_7=0$.
The equation associated with mask 81 then gives
$s_1+s_5=1$.
Consequently, $s_4=s_5=1+s_1$ and $s_2=s_1$.
It follows that $s_2+s_4=1$.
Substituting these relations into the equations
associated with masks 78 and 106 gives $s_3=s_6=0$.
Hence, the solution set is given by
\[
s=(s_1,s_1,0,1+s_1,1+s_1,0,0),
\]
where $s_1\in\{0,1\}$. In decimal notation, the solution set is $\{3,24\}$.

\paragraph{Quadruples 2, 4, 6, and 7.}
The corresponding pairs
\((\delta,\eta)\) in Table~\ref{tab:quadruples_ps_AD} are
\[
(78,81),\quad (9,18),\quad (81,106),\quad (9,82).
\]
Since \(s\cdot\delta=s\cdot\eta=1\) must hold for each
quadruple, we obtain six distinct equations over
\(\mathbb{F}_2\):

\begin{table}[htbp]
\centering
\footnotesize
\begin{tabular}{c|c|c}
\toprule
Equation & Binary mask form & Decimal mask ($\delta$ or $\eta$)\\
\midrule
$s_1+s_4=1$         & $\mathtt{0001001}\cdot s=1$ & 9   \\
$s_2+s_5=1$         & $\mathtt{0010010}\cdot s=1$ & 18  \\
$s_2+s_3+s_4+s_7=1$ & $\mathtt{1001110}\cdot s=1$ & 78  \\
$s_1+s_5+s_7=1$     & $\mathtt{1010001}\cdot s=1$ & 81  \\
$s_2+s_5+s_7=1$     & $\mathtt{1010010}\cdot s=1$ & 82  \\
$s_2+s_4+s_6+s_7=1$ & $\mathtt{1101010}\cdot s=1$ & 106 \\
\bottomrule
\end{tabular}
\caption{Equations obtained from quadruples $2,4,6,7$
over $\mathbb{F}_2$.}
\label{tab:equations_group3}
\end{table}

From the equations associated with masks 9 and 18 we get
$s_1+s_4=s_2+s_5=1$.
Substituting the second equality into the equation
associated with mask 82 gives $s_7=0$.
The equation associated with mask 81 then gives
$s_1+s_5=1$.
Consequently, $s_4=s_5=1+s_1$ and $s_2=s_1$.
It follows that $s_2+s_4=1$.
Substituting these relations into the equations
associated with masks 78 and 106 gives $s_3=s_6=0$.
Hence, the solution set is given by
\[
s=(s_1,s_1,0,1+s_1,1+s_1,0,0),
\]
where $s_1\in\{0,1\}$. In decimal notation, the solution set is $\{3,24\}$.

\paragraph{Implication of the solutions.}
Since all possible choices of the first seven basis monomials
cancel in all seven quadruples, and the three groups in
Table~\ref{tab:quad_groups} cover all possible choices of the eighth
basis mask $e$, the above analysis covers every possible combination
of the eight basis monomials.

As the solution set is $\{3,24\}$ in all three groups, the ninth
monomial must be either $x_1x_2$ or $x_4x_5$. However, neither monomial
belongs to the Fourier spectrum of $f$, since
$\widehat f(3)=\widehat f(24)=0$ as can be seen from the exact interpolation of $f$ \eqref{eq:f_exact} or Table~\ref{tab:four_variable_fourier}.
This contradicts the assumption that $r$ is a nine-term
Fourier-supported strict sign representation of $f$.
Thus, $d_{\mathrm{in}}(f)\geq 10$.
Together with the ten-term Fourier-supported witness $q$,
we obtain
\[
d_{\mathrm{in}}(f)=10.
\]
\clearpage
\bibliographystyle{amsplain}
\bibliography{references}

\end{document}